\PassOptionsToPackage{longnamesfirst}{natbib}
\documentclass[11pt,reqno]{amsart}
\usepackage[T1]{fontenc}
\usepackage[utf8]{inputenc}
\usepackage{lmodern,amsmath,amssymb,amsthm,mathtools}
\usepackage[a4paper,margin=28mm]{geometry}
\usepackage{microtype,booktabs}
\usepackage[hidelinks]{hyperref}
\usepackage[nameinlink,noabbrev]{cleveref}
\usepackage[numbers]{natbib}
\usepackage{mathrsfs}
\usepackage{stmaryrd}

\usepackage{etoolbox}
\makeatletter
\patchcmd{\@setauthors}{\MakeUppercase}{}{}{}
\patchcmd{\@settitle}{\uppercasenonmath\@title}{}{}{}
\patchcmd{\section}{\scshape}{}{}{}  
\patchcmd{\subsection}{\scshape}{}{}{}
\patchcmd{\subsubsection}{\scshape}{}{}{}
\patchcmd{\abstract}{\scshape}{}{}{}  
\makeatother

\newtheorem{theorem}{Theorem}[section]
\newtheorem{lemma}[theorem]{Lemma}
\newtheorem{proposition}[theorem]{Proposition}
\newtheorem{corollary}[theorem]{Corollary}
\newtheorem{problem}[theorem]{Problem}
\newtheorem{definition}[theorem]{Definition}
\theoremstyle{remark}
\newtheorem{remark}[theorem]{Remark}
\numberwithin{equation}{section}
\newcommand{\Z}{\mathbb Z}

\usepackage{mathrsfs}
\usepackage{needspace}
\usepackage{tikz}
\usetikzlibrary{arrows.meta,calc,decorations.pathreplacing}
\definecolor{figBlue}{HTML}{176C91}
\definecolor{figOrange}{HTML}{B65B2D}
\definecolor{figGreen}{HTML}{26745C}
\definecolor{figPaleBlue}{HTML}{E5F1F6}
\definecolor{figPaleOrange}{HTML}{FBECE3}
\definecolor{figGrey}{HTML}{68727C}
\definecolor{figPaleGrey}{HTML}{F0F2F4}
\tikzset{
  figtext/.style={font=\fontsize{10}{12}\selectfont},
  fighead/.style={font=\fontsize{10}{12}\selectfont\bfseries},
  figedge/.style={draw=black!80,line width=0.5pt},
  figboundary/.style={draw=figBlue,line width=1.2pt},
  figarrow/.style={-{Stealth[length=2.0mm]},draw=figBlue,line width=0.8pt},
  figghost/.style={draw=black!22,line width=0.4pt,dashed}}

\usepackage[font=small,labelfont=bf]{caption}
\usepackage{natbib}
\setcitestyle{numbers,square}

\usepackage{hyperref}
\hypersetup{
  colorlinks=true,
  citecolor=green,
  linkcolor=black,
  urlcolor=black
}
\usepackage{bookmark}

\newcommand{\N}{\mathbb N}
\newcommand{\R}{\mathbb R}
\newcommand{\E}{\mathbb E}
\newcommand{\Prob}{\mathbb P}
\newcommand{\HH}{\mathbb H}
\newcommand{\cF}{\mathcal F}
\newcommand{\cN}{\mathcal N}
\newcommand{\cT}{\mathcal T}
\newcommand{\cP}{\mathcal P}
\newcommand{\wtS}{\widetilde S_F}
\newcommand{\hatS}{\widehat S_F}
\newcommand{\wtF}{\widetilde F}
\newcommand{\wtz}{\widetilde z_o}

\DeclareMathOperator{\tr}{tr}
\DeclareMathOperator{\dev}{dev}
\DeclareMathOperator{\CAT}{CAT}

\title[Local weak convergence of uniform random fullerenes]{\large \bf Local weak convergence of uniform random fullerenes\footnote{The project is supported partially by CNNSF (No.\,12671180) and by
Hu Xiang Gao Ceng Ci Ren Cai Ju Jiao Gong Cheng-Chuang Xin Ren Cai (No.\,2019RS1057).}}

\author[]{Jing Liu$^a$, Kainan Xiang$^a$, Lang Zou$^b$\\
\footnotesize{$^a$Hunan Key Laboratory for Computation and Simulation in Science and Engineering \&\\
   Key Laboratory of Intelligent Computing and Information Processing of Ministry of Education \&\\
   School of Mathematics and Computational Science, Xiangtan University\\
   Xiangtan City 411105, Hunan Province, P. R. China\\
   $^b$School of Artificial Intelligence and Statistics, Xiangtan University\\
   Xiangtan City 411105, Hunan Province, P. R. China}\\
\footnotesize{Emails:  jingliu0813@126.com (Liu), \ \ kainan.xiang@xtu.edu.cn (Xiang)}\\
\footnotesize{\hskip 0mm langzou@xtu.edu.cn} (Zou)}

\InputIfFileExists{author_information.tex}{}{}
\date{}

\begin{document}

\begin{abstract}
We prove that uniform random fullerenes $F_N$ converge locally weakly to the
planar hexagonal lattice $\mathbb{H}$ as their size $N$ tends to infinity; which confirms
Conjecture~1 of Bille, Buchstaber, Coste, Kuriki and Spodarev [(2025). Random eigenvalues of graphenes and the triangulation of plane. \textit{J. Phys. A: Math. Theor.} {\bf 58(2)}, paper no. 025212.], and implies empirical spectral
distribution sequence of $\{F_N\}_N$ converges weakly in probability to the spectral measure
of $\mathbb{H}.$\\

\vskip 2mm


\end{abstract}
\maketitle
\pagestyle{plain}

\section{\bf Introduction and main result}
\label{sec:intro}
\setcounter{equation}{0}

The discovery of buckminsterfullerene, the carbon cage
$\mathrm{C}_{60}$ containing sixty carbon atoms, by Kroto, Heath, O'Brien, Curl and Smalley (1985) \cite{Kroto1985}, and the experimental isolation of atomically thin
carbon films by Novoselov, Geim, Morozov, Jiang, Zhang,
Dubonos, Grigorieva and Firsov (2004) \cite{Novoselov2004}, established two closely related
settings for the study of carbon structures. In fullerene cages,
carbon atoms form a closed network of pentagonal and hexagonal rings;
in graphene, the idealized bond network is the planar hexagonal
lattice. In 1996, Harold W. Kroto, Robert Curl and Richard E. Smalley were awarded the Nobel Prize in Chemistry for their pioneering discovery of fullerenes.
Then in 2010, Konstantin Novoselov and Andre Geim received the Nobel Prize in Physics for their groundbreaking work on the isolation and characterization of graphene.
Now these carbon structures have prompted sustained work in chemistry, physics and mathematics because their local bonding patterns are
similar, while their global geometries differ. A fundamentally significant natural mathematical
question is whether this similarity becomes an exact limiting
statement as the size of a fullerene increases.

Graph theory makes this question precise by retaining the atoms and
their bonds as vertices and edges. The resulting model separates the
combinatorial arrangement of rings from the choice of a spatial
realization of the molecule. Fullerene topology, symmetry and
enumeration were treated systematically in the atlas of Fowler and Manolopoulos (1995)
\cite{FowlerManolopoulos1995}; Andova, Kardo\v{s} and \v{S}krekovski (2016) \cite{Andova2016} survey later
developments in their mathematical study. One elementary feature
suggests a connection with graphene: every fullerene has twelve
pentagonal faces, whereas its number of hexagonal faces increases with
its size. Thus a vertex selected uniformly from a large cage is
unlikely to lie close to a pentagon. This observation motivates a
local limit, but a proof must also control identifications within
regions consisting entirely of hexagons.

Two lines of research provide tools for this problem. In the
combinatorial study of fullerenes, Brinkmann, von Nathusius and Palser (2002) \cite{Brinkmann2002} developed a
constructive enumeration of nanotube caps, while Bornh\"oft, Brinkmann and Greinus (2003)
\cite{Bornhoeft2003} established bounds for pentagon--hexagon patches
with short boundaries; subsequent boundary estimates were obtained
by Brinkmann and Van den Eynde (2019) \cite{BrinkmannEynde2019}. In a different direction, Thurston (1998)
\cite{Thurston1998} related triangulations of the sphere, meaning maps whose faces are
triangles, to the geometry of Euclidean cone surfaces and their spaces
of shapes. Such surfaces are flat away from isolated points at which
the total angle differs from that of the Euclidean plane.
Building on this geometric framework, Engel and Smillie (2025) \cite{EngelSmillie2025} gave
an exact enumeration of oriented fullerenes, in which a choice of
orientation of the sphere is part of the structure. These results
allow local geometric restrictions to be compared with the size of
the entire fullerene family.

The appropriate probabilistic notion is \emph{local weak convergence},
introduced for finite planar graphs by Benjamini and Schramm (2002) \cite{BenjaminiSchramm2001}
and developed in the framework of random rooted networks by
Aldous and Lyons (2007) \cite{AldousLyons2007}. It describes what a graph looks like within a
fixed graph distance of a uniformly chosen vertex. The construction
of the uniform infinite planar triangulation by
Angel and Schramm (2003) \cite{AngelSchramm2003} illustrates the role of this viewpoint in
random planar maps. Fullerenes form a much more constrained class:
their dual triangulations have only twelve vertices of degree five
and all remaining vertices of degree six. Identifying their local
limit requires showing that these constraints, together with uniform
sampling, select the planar lattice rather than a cylindrical local
geometry.

The spectral study of Bille, Buchstaber, Coste, Kuriki and Spodarev (2025) \cite{Bille2025} brings this question into
explicit focus. They analyze the spectral measures of the hexagonal
and triangular lattices, formulate the local convergence of uniform
random fullerenes to the hexagonal lattice as a conjecture (\cite[Conjecture 1]{Bille2025}). Our purpose is to prove that
conjecture and to quantify the probability of a local discrepancy by Theorem \ref{thm:main}.
\smallskip

Let $\N=\{1,2,\ldots\},\ \N_0=\{0,1,2,\ldots\}.$
For a graph $G=(V(G),E(G))$ with vertex set $V(G)$ and edge set $E(G)$, write $\deg_G(v)$ for the degree of vertex $v$ in $G$. For any finite set $A$, $|A|$ and $\# A$ both denote
its cardinality. A simple graph has no loops or parallel edges, a
$3$-regular graph has degree three at every vertex, and a
$3$-connected graph remains connected after deletion of any fewer than
three vertices. A $2$-connected graph has at least three vertices and
remains connected after deletion of any one vertex. A \emph{cut vertex}
of a connected graph is a vertex whose deletion disconnects it.
A planar graph admits an embedding without edge crossings, and is equipped with a particular such
embedding and a distinguished unbounded face. A face degree counts
the edge incidences along its boundary.

A \emph{fullerene} is a finite, simple, $3$-connected, $3$-regular planar
graph whose faces have degrees $5$ or $6$. By the standard embedding
consequence of Whitney's theorem on uniqueness of the dual
\cite[Theorem~11, p.~168]{Whitney1932}, its spherical embedding is
unique up to a homeomorphism of the sphere, possibly reversing
orientation, so we freely use the associated spherical map. Here a \emph{map}
records the embedding, including the faces and the cyclic order of
edges at each vertex. Unless an orientation is explicitly specified,
map isomorphisms may reverse the orientation of the supporting
surface. The isolated-pentagon rule (IPR), which forbids two
pentagonal faces from sharing an edge, is an additional restriction
and is not part of the fullerene definition \cite{Andova2016}.
Adjacent pentagons are therefore allowed throughout this paper (note Theorem \ref{thm:main} still holds for IPR fullerenes, see Remark \ref{rem:proof}).

If a fullerene has $N$ vertices, $p_5$ pentagonal faces and $p_6$ hexagonal ones, then it has $3N/2$ edges. By Euler's formula,
$p_5+p_6=N/2+2,\ 5p_5+6p_6=3N,$ and hence
\begin{equation}\label{eq:pentagons}
 p_5=12,\ p_6=N/2-10.
\end{equation}
For an embedded graph $F$, its \emph{dual} $F^*$ has one vertex for each
face of $F$ and an edge crossing each primal edge to join its two
incident faces. The dual of a fullerene is a triangulation, since each
primal vertex has degree three. Equivalently, this dual satisfies
\[
 \sum_{v\in V(F^*)}(6-\deg_{F^*}(v))=12.
\]
If its triangular faces are realized as unit equilateral triangles,
a dual vertex of degree five has total angle $5\pi/3$, and thus angle
deficit $\pi/3$, while a degree-six vertex has total angle $2\pi$.
Here the angle deficit means $2\pi$ minus the sum of the incident
triangle angles. The twelve pentagonal defects therefore account for
a fixed total angle deficit of $4\pi$.

Let
\[
 \cN=\{20\}\cup\{N\in\N:\,N\ge24\text{ and }N\text{ is even}\}
\]
be the feasible fullerene sizes \cite{Andova2016}, and $\cF_N$ the set of unlabelled graph isomorphism classes of fullerenes with $N$
vertices (set $\cF_N=\varnothing$ for $N\notin\cN$). An unlabelled
class identifies graphs whenever there is a bijection between their
vertex sets preserving adjacency. For each class, fix one
representative and use the same notation for the class and its
representative. Uniform vertex sampling in a representative induces
a law on rooted isomorphism classes independent of this choice.
Write $\Prob$ for probability and $\E$ for expectation in the model under consideration. For
$N\in\cN$, use the probability measure
\begin{equation}\label{eq:uniform}
 \Prob(F_N=F)=\frac1{|\cF_N|},\ F\in\cF_N.
\end{equation}
Conditional on $F_N$, the root $o_N$ is uniform in $V(F_N)$.
Thus probabilities involving $(F_N,o_N)$ average over both the graph
and its root. The notation $\Prob(\cdot\mid F_N)$ means that the graph
is held fixed and only the root is sampled. Note each
unlabelled cage has the same sampling probability, regardless of
its number of symmetries.

For graph $G=(V(G),E(G))$, denote its \emph{graph distance} by $d_G(\cdot,\cdot).$ Put
\[
 d_G(v,U)=\inf_{u\in U}d_G(v,u),\ d_G(v,\varnothing)=\infty,\ v\in V(G),\ U\subseteq V(G).
\]
A rooted graph $(G,o)$ is a graph with a distinguished vertex $o$.
For $r\in\N_0$, let $B_G(o,r)$ be the rooted subgraph induced by all
vertices at graph distance at most $r$ from $o$. The notation
$|B_G(o,r)|$ denotes its number of vertices.
The symbols $\cong$ and $\not\cong$ between rooted graphs mean
respectively the existence and nonexistence of a graph isomorphism
that maps one root to the other.

Let $\mathscr G_*$ be the set of
isomorphism classes of connected rooted locally finite simple graphs,
where locally finite means each vertex has finite degree. For convenience, we still use $(G,o)$ to denote its isomorphism class.
Define the following distance on $\mathscr G_*:$
\[
 d_{\mathrm{loc}}\bigl((G,o),(G',o')\bigr)=2^{-R((G,o),(G',o'))}\ \left(2^{-\infty}=0\right),\ \forall\,(G,o),(G',o')\in \mathscr G_*;
\]
where
\[
 R\bigl((G,o),(G',o')\bigr)
 =\sup\{r\in\N_0:B_G(o,r)\cong B_{G'}(o',r)\}
 \in\N_0\cup\{\infty\}.
\]
This gives the usual rooted local topology \cite{BenjaminiSchramm2001,AldousLyons2007}. A sequence of random finite
graphs converges locally weakly to $(G,o)$ if after choosing a uniform
vertex in each finite graph, the resulting rooted graphs converge in
distribution in this topology. Denote this convergence by
$\xrightarrow{\mathrm{lw}}$.

Let $\HH$ be the infinite planar hexagonal lattice (i.e.\,the
graph of vertices and edges of the tiling of $\mathbb{R}^2$ by
congruent regular hexagons) with a fixed vertex $\rho.$ A rooted radius-$r$ ball is called \emph{hexagonal} when it is
isomorphic to $B_{\HH}(\rho,r)$.

To state main result, introduce the following asymptotic notations. For functions $f(N)$ and
$g(N)>0$, the relation $f(N)=O_\theta(g(N))$ means that
$|f(N)|\le C_\theta g(N)$ for all sufficiently large $N$, for some
finite constant $C_\theta$ depending only on the fixed parameters
$\theta$. The relation $f(N)=\Theta_\theta(g(N))$ means that, in
addition, $f(N)\ge c_\theta g(N)$ for some $c_\theta>0$.
An omitted subscript suppresses any dependence on parameters already
declared fixed. Now our main result, confirming \cite[Conjecture 1]{Bille2025}, is as follows.

\begin{theorem}\label{thm:main}
Let $F_N$ be uniform on $\cF_N$, and conditionally let $o_N$ be uniform
in $V(F_N)$. As $N\to\infty$ through $\cN$, $(F_N,o_N)\xrightarrow{\mathrm{lw}}(\HH,\rho).$
More precisely, for every fixed $r\in\N_0$,
\begin{equation}\label{eq:main-rate}
 \Prob\bigl(B_{F_N}(o_N,r)\not\cong B_{\HH}(\rho,r)\bigr)
 =O_r\left(N^{-1}\right),\ \mbox{and}\ =\Theta_r\left(N^{-1}\right)\ \mbox{if further}\ r\ge 2.
\end{equation}
\end{theorem}

To state corollary of Theorem \ref{thm:main} (the spectral consequence of \cite[Conjecture 1]{Bille2025}), for a finite graph $G=(V(G),E(G))$ and $o\in V(G),$ denote by $\mu_r(G,o)$ the number of closed walks (paths) of length $r$ in $G$ starting from $o$, let $\lambda_{1},\cdots, \lambda_{\vert V(G)\vert}$ be $\vert V(G)\vert$ eigenvalues of the adjacency matrix $A_G$ of $G$ and ${\rm tr}\left(A_G^r\right)$  the trace of $A_G^r.$ Then $\max\limits_{1\le i\le\vert V(G)\vert}\vert\lambda_i\vert\le\max_{v\in V(G)}\deg_G(v);$ and
$$\frac{1}{\vert V(G)\vert}{\rm tr}\left(A_G^r\right)=\frac{1}{\vert V(G)\vert}\sum_{i=1}^{\vert V(G)\vert} \lambda_{i}^{r}=\frac{1}{\vert V(G)\vert}\sum\limits_{o\in
   V(G)}\mu_r(G,o)=\int_{\mathbb{R}}x^r\,{\rm d}\zeta_G(x),
$$
where $\zeta_G$ is the spectral measure of $G$ given by
$$\zeta_G=\frac{1}{\vert V(G)\vert}\sum\limits_{i=1}^{\vert V(G)\vert}\delta_{\lambda_i}\ (\mbox{each $\delta_{\lambda_i}$ is the Dirac measure centered at $\lambda_i$}).$$

When $(G,o)$ is a locally finite connected infinite rooted graph with
$$D=\sup\limits_{v\in V(G)}\left\{\deg_G(v)\right\}<\infty,$$
the adjacency operator $A_G$ on $\ell^2(V(G))$ is bounded and self-adjoint, $\Vert A_G\Vert\leq D,$ and the spectrum set $\sigma(A_G)$ of $A_G$ is contained in $[-D,D];$ and there is a unique spectral measure $\zeta_{G,o}$ supported by $\sigma(A_G)\subseteq [-D,D]$ such that
$$\int_{\mathbb{R}}x^{r}\,{\rm d}\zeta_{G,o}(x)=\left(A_G^r\mathbf{1}_{\{o\}}\right)(o)=\mu_r(G,o),\ r\in\mathbb{N}_0,$$
by the standard spectral theory of linear operators on Hilbert spaces.

Say a sequence $\{G_n\}_n$ of random finite graphs converges to a random rooted graph $(H,o)$ in trace moments (closed-walks) if
$$\lim\limits_{n\rightarrow\infty}\mathbb{E}\left[\int _{\mathbb{R}}x^r\,{\rm d}\zeta_{G_n}(x)\right]=\mathbb{E}\left[\int_{\mathbb{R}}x^r\,{\rm d}\zeta_{H,o}(x)\right],\ r\in\mathbb{N}_0;$$
equivalently, for any $r\in\mathbb{N}_0$, the expected number of closed walks of length $r$ in $G_n$ starting from the uniform vertex of $G_n$ converges to the expected number of closed walks of length $r$ starting at $o$ in $H$ as $n\rightarrow\infty.$ Say $\{G_n\}_n$ converges to $(H,o)$ in spectral measures, namely $\zeta_{G_n}$ converges weakly in probability to $\zeta_{H,o}$, if for any bounded continuous function $f$ on $\mathbb{R},$
$$\lim\limits_{n\rightarrow\infty}\mathbb{E}\left[\int _{\mathbb{R}}f(x)\,{\rm d}\zeta_{G_n}(x)\right]=\mathbb{E}\left[\int_{\mathbb{R}}f(x)\,{\rm d}\zeta_{H,o}(x)\right].$$
Notice when degrees of $H$ and each $G_n$ are bounded above by a constant $D\in\mathbb{N},$ $\zeta_{H,o}$ and each $\zeta_{G_n}$ are almost surely supported by $[-D,D],$ and these two convergences are equivalent.

\begin{corollary}\label{cor:moments}
For each fixed $r\in\mathbb{N}_0$, as $N\to\infty$ through $\cN$,
\begin{equation}\label{eq:L1-moments}
 \E\left|\frac1N\tr\left(A_{F_N}^r\right)-\mu_r(\HH,\rho)\right|=O_r\left(N^{-1}\right);
\end{equation}
and $F_N$ converges to $(\HH,\rho)$ in spectral measures.


\end{corollary}

\begin{remark}[Euler characteristic and the limiting mechanism]
For a finite surface cellulation, its \emph{Euler characteristic} is
$$\mbox{vertex number - edge number + face number.}$$
Every finite fullerene is embedded on $S^2$ and has Euler characteristic $2;$ whereas a hexagonal cellulation of a torus has Euler characteristic $0$.
Note the local limit $\HH$ is planar and flat. Local weak convergence concerns a bounded
neighbourhood of a random vertex, so the total curvature and global
topology need not be visible in the limit. There is consequently no
continuous change of Euler characteristic in the convergence considered here.

This distinction also explains why size alone is insufficient. A \emph{capped nanotube} consists of two finite end patches joined
by a hexagonal cylindrical region. For suitable families, the
cylinder can grow in length while its circumference stays fixed.
A uniform vertex then lies predominantly in the cylindrical region,
where paths can go around the tube and create identifications absent
from the planar lattice. Such a sequence need not have the planar
hexagonal lattice as its local limit \cite[Section~4]{Bille2025}.
The arrangement of the pentagons and the symmetries of the cage can
therefore affect the behaviour of a chosen deterministic family. To obtain the local limit $\HH,$
one needs to show the tube families capable of causing a discrepancy at a fixed observation radius are sufficiently rare,
\end{remark}

\begin{remark}[On proof of Theorem \ref{thm:main}]\label{rem:proof} The proof identifies the geometric obstruction before estimating its
probability. For a fixed radius $r$, a non-hexagonal ball sufficiently
far from every pentagon produces a short \emph{essential cycle}, meaning
a simple closed graph path that cannot be continuously contracted to a
point on the sphere punctured once inside each pentagonal face.
Boundary estimates and successive removal of boundary layers then
show that the entire fullerene is a capped nanotube of one of finitely
many tube types, with circumference bounded in terms of $r$.
This structural restriction permits the exceptional graphs to be
controlled by enumeration.
The punctures are single interior points of the pentagonal faces,
so they remain disjoint even when pentagons share an edge. This
choice permits the same covering-space argument for both IPR and
non-IPR fullerenes, and makes Theorem \ref{thm:main} still hold for IPR fullerenes.

The counting step separates two contributions. Roots within a
bounded graph distance of the twelve pentagons occupy a number of
vertices bounded solely in terms of $r$, and hence have
probability $O_r\left(N^{-1}\right)$. The relevant tube families contribute only
$O_r(N)$ isomorphism classes of size $N$, whereas fullerene enumeration
gives $|\cF_N|\ge cN^9$ for a positive constant $c$ independent of $N$.
Thus the tube contribution has probability $O_r\left(N^{-8}\right)$.
The required comparison for unlabelled graph classes is deduced from
the oriented enumeration of Engel and Smillie (2025) \cite{EngelSmillie2025} in
Proposition~\ref{prop:enumeration}, which explicitly accounts for
possible orientation reversal. Combining the contributions proves the upper bound,
while the unavoidable pentagonal faces provide a lower bound of
order $N^{-1}$ for $r\ge2$. The quantitative result therefore records
both the persistence of the twelve defects and the rarity of narrow
tubes.
\end{remark}

The paper is organized as follows. Section~\ref{sec:inputs} collects
the patch boundary estimates, nanotube counting bounds and fullerene
enumeration used in proof of Theorem \ref{thm:main}. Section~\ref{sec:geometry} constructs
the covering-space model and proves that a local discrepancy away
from the pentagons forces a tube of bounded circumference.
Section~\ref{sec:proof} combines the geometric and counting bounds to
prove Theorem~\ref{thm:main}, and then derives the spectral consequence.
Section~\ref{sec:remark} gives some problems for further study.

\section{\bf Patches, nanotubes, and enumeration}
\label{sec:inputs}
\setcounter{equation}{0}

We collect/prove the deterministic and enumerative results used in proof of Theorem \ref{thm:main}. Our terminology
for patches follows Bornh\"oft, Brinkmann and Greinus (2003) \cite{Bornhoeft2003}. A plane-map isomorphism
preserves the vertex, edge and face incidences and the distinguished
outer face, with cyclic orders preserved up to simultaneous reversal.
We call two vertices, or two faces, \emph{adjacent} when they share an
edge. The length $|C|$ of a cycle $C$ is its number of edges, and a
simple cycle visits no vertex twice except for the return to its
starting vertex.
A \emph{walk} of length $L\in\N_0$ is a sequence of vertices
$v_0,\ldots,v_L$ with consecutive vertices adjacent; repetitions are
allowed. It is \emph{closed} when $v_L=v_0$. A length-zero walk
consists only of its starting vertex.

\begin{definition}\label{def:patch}
A \emph{pentagon--hexagon patch}, or simply a \emph{patch}, is a
finite $2$-connected plane graph whose bounded faces are pentagons or
hexagons, whose interior vertices have degree $3$, and whose boundary
vertices have degree $2$ or $3$ in the patch. For $h,p\in\N_0$, a patch
with $h$ hexagons and $p$ pentagons is an \emph{$(h,p)$-patch}. For a patch $P$, its outer boundary
is a simple cycle denoted by $\partial P$, and its length is
$b(P)=|\partial P|$. When discussing regions and gluing, we also regard
$P$ as the closed cell complex obtained by filling its bounded faces;
this is a finite cell complex whose underlying region is a closed
topological disc.
\end{definition}

A \emph{boundary face} is a bounded face sharing an edge with the
outer boundary; all other bounded faces are called \emph{internal}.
In a patch, any bounded face incident with an outer-boundary vertex is
also a boundary face, since that vertex has degree at most three.
For a collection $\cP=\{P_1,\ldots,P_k\}$ of disjoint patches, set
\[
 b(\cP)=\sum_{i=1}^k b(P_i),\ b(\varnothing)=0.
\]
Deleting all boundary faces means retaining precisely the vertices and
edges belonging to the remaining bounded faces. The resulting nonempty
components form a patch-set, denoted by $P^-$, as in
\cite{Bornhoeft2003}; components consisting of no bounded face are
discarded. We use this operation only when every deleted face is a
hexagon. Thus $b(P^-)$ is the sum of the boundary lengths of the
retained patches, rather than the boundary length of a single
necessarily connected graph. If $P^-$ has just one member, denote
that remaining patch by $P_{\mathrm{rem}}$. Then
$P^-=\{P_{\mathrm{rem}}\}$ and $b(P^-)=b(P_{\mathrm{rem}})$.

The \emph{inner dual} of a patch has one vertex for each bounded face
and one edge for each pair of bounded faces sharing an edge.
\emph{Face-distance} is graph distance in this inner dual. In
particular, a boundary face has face-distance zero from the set of
boundary faces. Each peeling step retains the faces at positive
face-distance from the current boundary and then applies the same rule
to the surviving components.

\begin{figure}[htbp]
\centering
\begin{tikzpicture}[figtext,x=1cm,y=1cm]
\node[fighead] at (3.1,3.05) {(a) A $(7,0)$-patch $P$};
\node[fighead] at (10.7,3.05) {(b) After boundary peeling};
\begin{scope}[shift={(3.1,0.6)},scale=0.8]
\path[fill=figPaleGrey] (1.00000000,0.00000000) -- (0.50000000,0.86602540) -- (-0.50000000,0.86602540) -- (-1.00000000,0.00000000) -- (-0.50000000,-0.86602540) -- (0.50000000,-0.86602540) -- cycle;
\path[fill=figPaleBlue] (2.50000000,0.86602540) -- (2.00000000,1.73205081) -- (1.00000000,1.73205081) -- (0.50000000,0.86602540) -- (1.00000000,0.00000000) -- (2.00000000,0.00000000) -- cycle;
\path[fill=figPaleBlue] (1.00000000,1.73205081) -- (0.50000000,2.59807621) -- (-0.50000000,2.59807621) -- (-1.00000000,1.73205081) -- (-0.50000000,0.86602540) -- (0.50000000,0.86602540) -- cycle;
\path[fill=figPaleBlue] (-0.50000000,0.86602540) -- (-1.00000000,1.73205081) -- (-2.00000000,1.73205081) -- (-2.50000000,0.86602540) -- (-2.00000000,0.00000000) -- (-1.00000000,0.00000000) -- cycle;
\path[fill=figPaleBlue] (-0.50000000,-0.86602540) -- (-1.00000000,0.00000000) -- (-2.00000000,0.00000000) -- (-2.50000000,-0.86602540) -- (-2.00000000,-1.73205081) -- (-1.00000000,-1.73205081) -- cycle;
\path[fill=figPaleBlue] (1.00000000,-1.73205081) -- (0.50000000,-0.86602540) -- (-0.50000000,-0.86602540) -- (-1.00000000,-1.73205081) -- (-0.50000000,-2.59807621) -- (0.50000000,-2.59807621) -- cycle;
\path[fill=figPaleBlue] (2.50000000,-0.86602540) -- (2.00000000,0.00000000) -- (1.00000000,0.00000000) -- (0.50000000,-0.86602540) -- (1.00000000,-1.73205081) -- (2.00000000,-1.73205081) -- cycle;
\draw[figedge] (-2.50000000,-0.86602540) -- (-2.00000000,-1.73205081);
\draw[figedge] (-2.50000000,-0.86602540) -- (-2.00000000,0.00000000);
\draw[figedge] (-2.50000000,0.86602540) -- (-2.00000000,0.00000000);
\draw[figedge] (-2.50000000,0.86602540) -- (-2.00000000,1.73205081);
\draw[figedge] (-2.00000000,-1.73205081) -- (-1.00000000,-1.73205081);
\draw[figedge] (-2.00000000,0.00000000) -- (-1.00000000,0.00000000);
\draw[figedge] (-2.00000000,1.73205081) -- (-1.00000000,1.73205081);
\draw[figedge] (-1.00000000,-1.73205081) -- (-0.50000000,-2.59807621);
\draw[figedge] (-1.00000000,-1.73205081) -- (-0.50000000,-0.86602540);
\draw[figedge] (-1.00000000,0.00000000) -- (-0.50000000,-0.86602540);
\draw[figedge] (-1.00000000,0.00000000) -- (-0.50000000,0.86602540);
\draw[figedge] (-1.00000000,1.73205081) -- (-0.50000000,0.86602540);
\draw[figedge] (-1.00000000,1.73205081) -- (-0.50000000,2.59807621);
\draw[figedge] (-0.50000000,-2.59807621) -- (0.50000000,-2.59807621);
\draw[figedge] (-0.50000000,-0.86602540) -- (0.50000000,-0.86602540);
\draw[figedge] (-0.50000000,0.86602540) -- (0.50000000,0.86602540);
\draw[figedge] (-0.50000000,2.59807621) -- (0.50000000,2.59807621);
\draw[figedge] (0.50000000,-2.59807621) -- (1.00000000,-1.73205081);
\draw[figedge] (0.50000000,-0.86602540) -- (1.00000000,-1.73205081);
\draw[figedge] (0.50000000,-0.86602540) -- (1.00000000,0.00000000);
\draw[figedge] (0.50000000,0.86602540) -- (1.00000000,0.00000000);
\draw[figedge] (0.50000000,0.86602540) -- (1.00000000,1.73205081);
\draw[figedge] (0.50000000,2.59807621) -- (1.00000000,1.73205081);
\draw[figedge] (1.00000000,-1.73205081) -- (2.00000000,-1.73205081);
\draw[figedge] (1.00000000,0.00000000) -- (2.00000000,0.00000000);
\draw[figedge] (1.00000000,1.73205081) -- (2.00000000,1.73205081);
\draw[figedge] (2.00000000,-1.73205081) -- (2.50000000,-0.86602540);
\draw[figedge] (2.00000000,0.00000000) -- (2.50000000,-0.86602540);
\draw[figedge] (2.00000000,0.00000000) -- (2.50000000,0.86602540);
\draw[figedge] (2.00000000,1.73205081) -- (2.50000000,0.86602540);
\draw[figboundary] (2.00000000,1.73205081) -- (2.50000000,0.86602540);
\draw[figboundary] (1.00000000,1.73205081) -- (2.00000000,1.73205081);
\draw[figboundary] (2.00000000,0.00000000) -- (2.50000000,0.86602540);
\draw[figboundary] (0.50000000,2.59807621) -- (1.00000000,1.73205081);
\draw[figboundary] (-0.50000000,2.59807621) -- (0.50000000,2.59807621);
\draw[figboundary] (-1.00000000,1.73205081) -- (-0.50000000,2.59807621);
\draw[figboundary] (-2.00000000,1.73205081) -- (-1.00000000,1.73205081);
\draw[figboundary] (-2.50000000,0.86602540) -- (-2.00000000,1.73205081);
\draw[figboundary] (-2.50000000,0.86602540) -- (-2.00000000,0.00000000);
\draw[figboundary] (-2.50000000,-0.86602540) -- (-2.00000000,0.00000000);
\draw[figboundary] (-2.50000000,-0.86602540) -- (-2.00000000,-1.73205081);
\draw[figboundary] (-2.00000000,-1.73205081) -- (-1.00000000,-1.73205081);
\draw[figboundary] (-1.00000000,-1.73205081) -- (-0.50000000,-2.59807621);
\draw[figboundary] (-0.50000000,-2.59807621) -- (0.50000000,-2.59807621);
\draw[figboundary] (0.50000000,-2.59807621) -- (1.00000000,-1.73205081);
\draw[figboundary] (2.00000000,0.00000000) -- (2.50000000,-0.86602540);
\draw[figboundary] (1.00000000,-1.73205081) -- (2.00000000,-1.73205081);
\draw[figboundary] (2.00000000,-1.73205081) -- (2.50000000,-0.86602540);
\fill[black!85] (0.50000000,0.86602540) circle (1.6pt);
\fill[black!85] (1.00000000,0.00000000) circle (1.6pt);
\fill[black!85] (-0.50000000,0.86602540) circle (1.6pt);
\fill[black!85] (-1.00000000,0.00000000) circle (1.6pt);
\fill[black!85] (-0.50000000,-0.86602540) circle (1.6pt);
\fill[black!85] (0.50000000,-0.86602540) circle (1.6pt);
\draw[figBlue,fill=white,line width=0.7pt] (2.00000000,1.73205081) circle (1.8pt);
\draw[figBlue,fill=white,line width=0.7pt] (2.50000000,0.86602540) circle (1.8pt);
\fill[black!85] (1.00000000,1.73205081) circle (1.6pt);
\fill[black!85] (2.00000000,0.00000000) circle (1.6pt);
\draw[figBlue,fill=white,line width=0.7pt] (0.50000000,2.59807621) circle (1.8pt);
\draw[figBlue,fill=white,line width=0.7pt] (-0.50000000,2.59807621) circle (1.8pt);
\fill[black!85] (-1.00000000,1.73205081) circle (1.6pt);
\draw[figBlue,fill=white,line width=0.7pt] (-2.00000000,1.73205081) circle (1.8pt);
\draw[figBlue,fill=white,line width=0.7pt] (-2.50000000,0.86602540) circle (1.8pt);
\fill[black!85] (-2.00000000,0.00000000) circle (1.6pt);
\draw[figBlue,fill=white,line width=0.7pt] (-2.50000000,-0.86602540) circle (1.8pt);
\draw[figBlue,fill=white,line width=0.7pt] (-2.00000000,-1.73205081) circle (1.8pt);
\fill[black!85] (-1.00000000,-1.73205081) circle (1.6pt);
\fill[black!85] (1.00000000,-1.73205081) circle (1.6pt);
\draw[figBlue,fill=white,line width=0.7pt] (-0.50000000,-2.59807621) circle (1.8pt);
\draw[figBlue,fill=white,line width=0.7pt] (0.50000000,-2.59807621) circle (1.8pt);
\draw[figBlue,fill=white,line width=0.7pt] (2.50000000,-0.86602540) circle (1.8pt);
\draw[figBlue,fill=white,line width=0.7pt] (2.00000000,-1.73205081) circle (1.8pt);
\node[align=center] at (0,0) {internal\\face};
\end{scope}
\node at (3.1,-1.9) {$h=7,\ p=0,\ b(P)=18$};
\draw[figarrow] (6.0,0.7) -- (7.7,0.7);
\node[align=center,text=figBlue] at (6.85,1.45) {delete the six\\boundary faces};
\begin{scope}[shift={(10.7,0.6)},scale=0.8]
\draw[figghost] (2.50000000,0.86602540) -- (2.00000000,1.73205081) -- (1.00000000,1.73205081) -- (0.50000000,0.86602540) -- (1.00000000,0.00000000) -- (2.00000000,0.00000000) -- cycle;
\draw[figghost] (1.00000000,1.73205081) -- (0.50000000,2.59807621) -- (-0.50000000,2.59807621) -- (-1.00000000,1.73205081) -- (-0.50000000,0.86602540) -- (0.50000000,0.86602540) -- cycle;
\draw[figghost] (-0.50000000,0.86602540) -- (-1.00000000,1.73205081) -- (-2.00000000,1.73205081) -- (-2.50000000,0.86602540) -- (-2.00000000,0.00000000) -- (-1.00000000,0.00000000) -- cycle;
\draw[figghost] (-0.50000000,-0.86602540) -- (-1.00000000,0.00000000) -- (-2.00000000,0.00000000) -- (-2.50000000,-0.86602540) -- (-2.00000000,-1.73205081) -- (-1.00000000,-1.73205081) -- cycle;
\draw[figghost] (1.00000000,-1.73205081) -- (0.50000000,-0.86602540) -- (-0.50000000,-0.86602540) -- (-1.00000000,-1.73205081) -- (-0.50000000,-2.59807621) -- (0.50000000,-2.59807621) -- cycle;
\draw[figghost] (2.50000000,-0.86602540) -- (2.00000000,0.00000000) -- (1.00000000,0.00000000) -- (0.50000000,-0.86602540) -- (1.00000000,-1.73205081) -- (2.00000000,-1.73205081) -- cycle;
\path[fill=figPaleGrey] (1.00000000,0.00000000) -- (0.50000000,0.86602540) -- (-0.50000000,0.86602540) -- (-1.00000000,0.00000000) -- (-0.50000000,-0.86602540) -- (0.50000000,-0.86602540) -- cycle;
\draw[figboundary] (-1.00000000,0.00000000) -- (-0.50000000,-0.86602540);
\draw[figboundary] (-1.00000000,0.00000000) -- (-0.50000000,0.86602540);
\draw[figboundary] (-0.50000000,-0.86602540) -- (0.50000000,-0.86602540);
\draw[figboundary] (-0.50000000,0.86602540) -- (0.50000000,0.86602540);
\draw[figboundary] (0.50000000,-0.86602540) -- (1.00000000,0.00000000);
\draw[figboundary] (0.50000000,0.86602540) -- (1.00000000,0.00000000);
\draw[figBlue,fill=white,line width=0.7pt] (-1.00000000,0.00000000) circle (1.8pt);
\draw[figBlue,fill=white,line width=0.7pt] (-0.50000000,-0.86602540) circle (1.8pt);
\draw[figBlue,fill=white,line width=0.7pt] (0.50000000,-0.86602540) circle (1.8pt);
\draw[figBlue,fill=white,line width=0.7pt] (1.00000000,0.00000000) circle (1.8pt);
\draw[figBlue,fill=white,line width=0.7pt] (-0.50000000,0.86602540) circle (1.8pt);
\draw[figBlue,fill=white,line width=0.7pt] (0.50000000,0.86602540) circle (1.8pt);
\node at (0,0) {$P_{\mathrm{rem}}$};
\end{scope}
\node at (10.7,-1.9) {$(1,0)$-patch $P_{\mathrm{rem}}$,\quad $b(P^-)=6$};
\draw[figboundary] (0.8,-2.55) -- (1.3,-2.55);
\node[anchor=west] at (1.4,-2.55) {outer boundary};
\draw[figBlue,fill=white,line width=0.7pt] (5.2,-2.55) circle (1.8pt);
\node[anchor=west] at (5.4,-2.55) {degree $2$};
\fill (8.0,-2.55) circle (1.6pt);
\node[anchor=west] at (8.2,-2.55) {degree $3$};
\node[text=figGrey] at (7.0,-3.15) {$6=18-2(6-0)$: equality in the peeling bound};
\end{tikzpicture}%
\caption{An exact hexagonal patch illustrating Definition~\ref{def:patch}
and Proposition~\ref{prop:peeling}. The left panel has seven hexagons,
no pentagons, and an outer boundary of $18$ edges; twelve boundary
vertices have degree two and six have degree three. The six blue
boundary hexagons each share two edges with other boundary hexagons.
The central hexagon is internal. On the right, the central hexagon
together with its six vertices and edges is the remaining
$(1,0)$-patch $P_{\mathrm{rem}}$, and
$P^-=\{P_{\mathrm{rem}}\}$. Dashed outlines locate the deleted faces.
Thus $b(P^-)=b(P_{\mathrm{rem}})=6=18-2(6-0)$, an equality
example of the peeling bound with $p=0$.}
\label{fig:patch-peeling}
\end{figure}
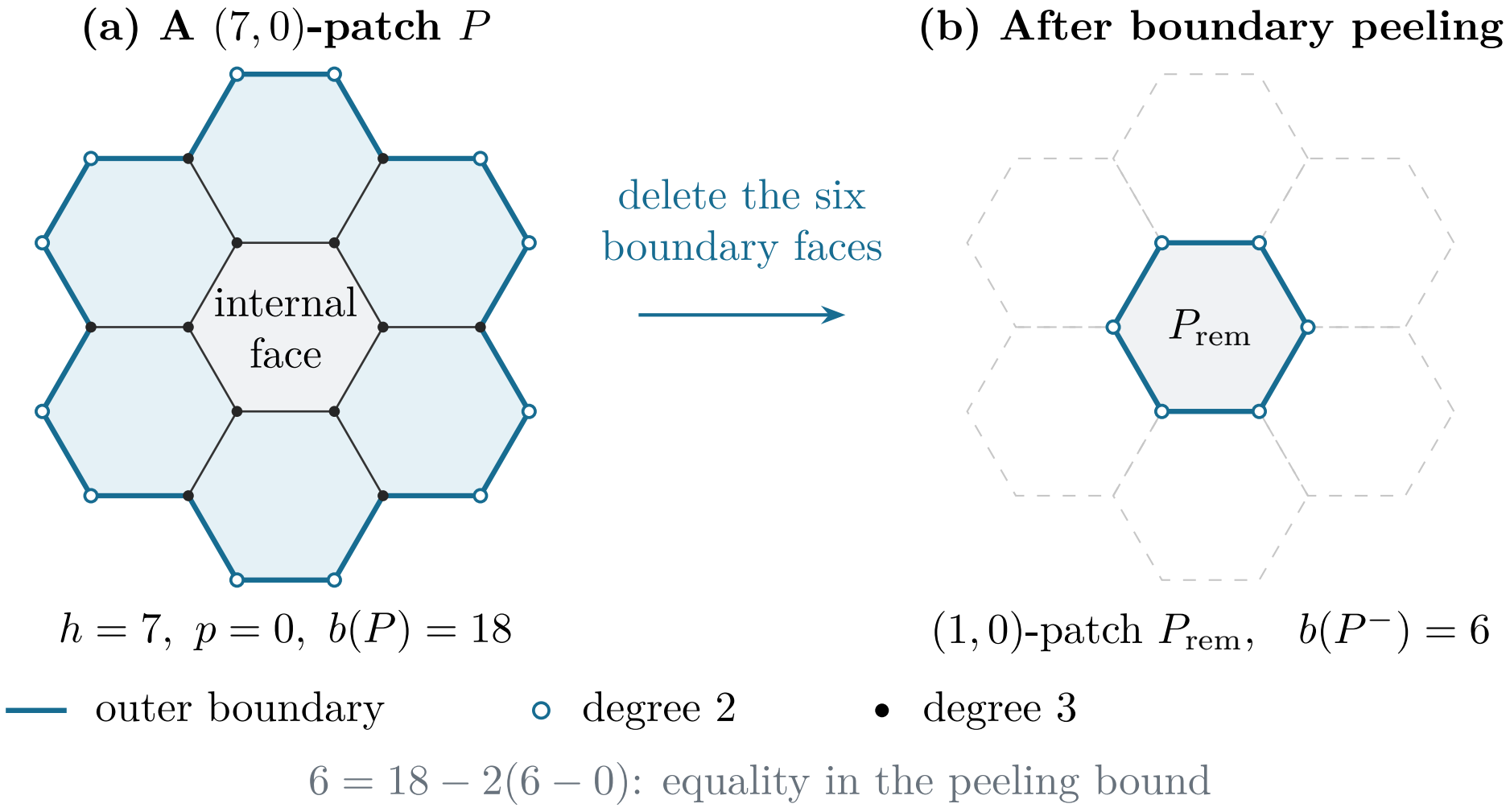

Figure~\ref{fig:patch-peeling} gives an explicit patch and its first
peeling step. In particular, it distinguishes a boundary face from an
internal face and shows which vertices and edges are retained after
the boundary faces are deleted.

\begin{proposition}[Bounded boundary and fewer than six pentagons]
\label{prop:finite-patches}
For every fixed boundary-length upper bound $\beta\in\N$ and every
$p\in\{0,1,\ldots,5\}$, only finitely many plane-map isomorphism classes
of $(h,p)$-patches have boundary length at most $\beta$.
In particular, the following number is finite:
\[
 M(\beta,p)=\max\bigl(\{0\}\cup
 \{h:\text{an $(h,p)$-patch $P$ with $b(P)\le\beta$ exists}\}\bigr).
\]
Here $\beta$ is prescribed independently of the patch $P$, whose
actual boundary length is $b(P)$. Thus $M(\beta,p)$ is the largest
possible hexagon count under these constraints, with value zero if
no such patch exists.
\end{proposition}

\begin{proof}
The boundary estimates in \cite[Corollary~17]{Bornhoeft2003} imply that,
for fixed $p<6$, the minimum possible boundary length tends to infinity
with $h$. Thus $h$ is bounded when $b(P)\le\beta$. If $n_2(P)$ counts
degree-two boundary vertices, then $n_2(P)\le b(P)\le\beta$.
Euler's formula and the degree sum give
\[
 |V(P)|=2(h+p)+n_2(P)-2\le2(h+p)+\beta-2.
\]
The vertex number is therefore bounded, and there are only finitely many
plane maps of bounded size.
\end{proof}

\begin{proposition}[Boundary peeling]\label{prop:peeling}
Let $P$ be an $(h,p)$-patch with $p\le6$, at least one internal face,
and only hexagons on its boundary. Then
\begin{equation}\label{eq:peeling}
 b(P^-)\le b(P)-2(6-p).
\end{equation}
Equality holds if and only if every boundary hexagon shares exactly two
edges with other boundary hexagons. In the equality case, each boundary
hexagon has connected intersection with the outer boundary, and the
adjacency graph of the boundary hexagons is a simple cycle.
\end{proposition}

\begin{proof}
The inequality and its equality condition are
\cite[Lemma~9]{Bornhoeft2003}. Their proof also gives connected
intersection of each boundary hexagon with the outer boundary in the
equality case. The corresponding argument, including this equality
analysis, appears in the more general setting of Brinkmann and Van den Eynde (2019)
\cite[Lemmas~5 and~7]{BrinkmannEynde2019}. The inner dual induced by the boundary faces is connected: consecutive
boundary faces encountered while traversing the outer boundary share
an edge. Moreover, two bounded faces in a patch with at most six
pentagons share at most one edge
\cite[Corollary~5]{Bornhoeft2003}. Consequently the induced adjacency
graph is simple, connected and $2$-regular in the equality case, hence
is a cycle.
\end{proof}

We regard $\HH$ also as its hexagonal \emph{cellulation} of the plane:
the vertices and edges of the graph together with its filled hexagonal
faces. Its translation lattice $\Lambda$ is the additive group of all
vectors whose translations preserve this cellulation. Choose primitive
generators $a_1,a_2$ of equal length meeting at angle $\pi/3$, so that
$\Lambda=\Z a_1\oplus\Z a_2\cong\Z^2$; here $\oplus$ indicates the
unique decomposition into integer multiples of these two generators,
and $\cong$ denotes a group isomorphism. A \emph{standard hexagonal
cylinder} is the quotient $\HH/\langle\tau\rangle$ by a nonzero lattice
translation $\tau\in\Lambda$, where
$\langle\tau\rangle=\{j\tau:j\in\Z\}$ is the subgroup it generates.
The quotient identifies cells that differ by an integer multiple of
$\tau$. Up to symmetries of the tiling, write
$\tau_{\ell,m}=\ell a_1+m a_2$, with integer \emph{tube parameters}
$(\ell,m)$ satisfying $\ell\ge m\ge0$ and $\ell>0$; see
\cite{Brinkmann2002,Andova2016}. A finite standard tube segment is a
compact annular subcomplex between two disjoint essential simple
cycles in this cylinder. Cutting cycles need not have a prescribed
boundary pattern.

Here a \emph{subcomplex} is a union of cells containing the boundary
cells of each included cell. A cylinder is a surface homeomorphic to
$S^1\times\R$ and an annulus is homeomorphic to $S^1\times[0,1]$, where
$S^1$ is the circle and $\R$ is the real line. An \emph{essential}
cycle in the cylinder cannot be continuously contracted to a point
within that cylinder. More generally, a loop is \emph{null-homotopic}
in a surface if such a contraction exists. Two regions are
\emph{homeomorphic} when a continuous bijection with continuous
inverse identifies them; $\cong$ between topological spaces will mean
homeomorphism.

A \emph{compatible cap} is a six-pentagon patch that can be glued along
its boundary to an infinite end of the standard cylinder, producing a
cubic plane map with one cylindrical end. The end may be cut along any
essential simple cycle. Thus compatibility concerns the infinite
cylindrical continuation, not a particular choice of cutting cycle.
The cyclic sequence of vertex degrees in the cap is its \emph{boundary
sequence}.

\begin{definition}[Nice cap]\label{def:nice-cap}
For fixed tube parameters $(\ell,m)$, a \emph{nice cap} is a compatible
six-pentagon cap whose boundary sequence, with a suitable starting point
and orientation, is the cyclic word
\[
 (23)^\ell(32)^m,
\]
where each digit is the degree, within the cap, of the corresponding
boundary vertex. Juxtaposition concatenates words, $(23)^\ell$ means
$\ell$ repetitions of the two-entry word $(2,3)$, and $(32)^m$ means
$m$ repetitions of $(3,2)$. An exponent zero contributes an empty word.
The boundary sequence is read cyclically, so changing its starting
vertex cyclically rotates it. The cap must also have at least one
pentagon incident with the boundary.
\end{definition}

We use the nice-cap convention of Andova, Kardo\v{s} and \v{S}krekovski (2016)
\cite[Section~2.1.3]{Andova2016}. That section explains its relation to
the normalization in Brinkmann, von Nathusius and Palser (2002) \cite{Brinkmann2002}; the conventions differ by a
bounded adjustment of the cutting boundary for fixed $(\ell,m)$.
The boundary length in Definition~\ref{def:nice-cap} is
$b_{\ell,m}=2(\ell+m)$.

\begin{definition}[Capped nanotube]\label{def:nanotube}
A \emph{capped nanotube of type $(\ell,m)$} is a fullerene obtained by
gluing two compatible six-pentagon caps to the boundary cycles of a
finite standard $(\ell,m)$-tube segment. Cyclic boundary phases are part
of the gluing data: a phase is the relative starting position used to
identify the vertices of the two boundary cycles. We also allow the
degenerate case of gluing the two
caps directly along a common compatible boundary, with no intervening
faces.
\end{definition}

\begin{proposition}[Finite cap theorem]\label{prop:finite-caps}
For every fixed $(\ell,m)$, only finitely many plane-map isomorphism
classes of nice caps are compatible with that tube type.
\end{proposition}

\begin{proof}
We use the boundary-edge subdivision argument described in
\cite[Introduction]{Bornhoeft2003}, adapting it to the nice-cap
convention in Definition~\ref{def:nice-cap}.
Let $P$ be a nice cap with $h$ hexagons and boundary length
$b=2(\ell+m)$. A pentagon incident with the boundary shares an edge
with it. Subdivide one such outer-boundary edge by inserting a new
degree-two vertex. The chosen pentagon becomes a hexagon, and the
result is a $(h+1,5)$-patch with boundary length $b+1$.
Applying Proposition~\ref{prop:finite-patches} with the boundary-length
upper bound $\beta=b+1$ gives
\[
 h+1\le M(b+1,5).
\]
The original cap has a bounded number of vertices by the Euler and
degree-sum calculation in that proposition. There are therefore only
finitely many possible plane maps. This proves finiteness directly for
the convention in Definition~\ref{def:nice-cap}.
\end{proof}

\begin{figure}[htbp]
\centering
\begin{tikzpicture}[figtext,x=1cm,y=1cm]
\node[fighead] at (3.0,3.9) {(a) Before subdivision};
\node[fighead] at (10.9,3.9) {(b) After subdivision};
\begin{scope}[shift={(3.0,1.9)}]
\path[fill=figPaleOrange] (0.00000000,1.45000000) -- (-1.37903195,0.44807464) -- (-0.85228862,-1.17307464) -- (0.85228862,-1.17307464) -- (1.37903195,0.44807464) -- cycle;
\draw[figedge] (0.00000000,1.45000000) -- (-1.37903195,0.44807464) -- (-0.85228862,-1.17307464) -- (0.85228862,-1.17307464) -- (1.37903195,0.44807464) -- cycle;
\draw[figboundary] (-0.85228862,-1.17307464) -- (0.85228862,-1.17307464);
\fill[black!85] (0.00000000,1.45000000) circle (1.6pt);
\fill[black!85] (-1.37903195,0.44807464) circle (1.6pt);
\fill[black!85] (-0.85228862,-1.17307464) circle (1.6pt);
\fill[black!85] (0.85228862,-1.17307464) circle (1.6pt);
\fill[black!85] (1.37903195,0.44807464) circle (1.6pt);
\draw[figBlue,dashed,line width=0.7pt] (-0.85228862,-1.17307500) -- (-1.40,-1.50);
\draw[figBlue,dashed,line width=0.7pt] (0.85228862,-1.17307500) -- (1.40,-1.50);
\node at (0,0) {face: five edges};
\end{scope}
\begin{scope}[shift={(10.9,1.9)}]
\path[fill=figPaleOrange] (0.00000000,1.45000000) -- (-1.37903195,0.44807464) -- (-0.85228862,-1.17307464) -- (0.00000000,-1.17307464) -- (0.85228862,-1.17307464) -- (1.37903195,0.44807464) -- cycle;
\draw[figedge] (0.00000000,1.45000000) -- (-1.37903195,0.44807464) -- (-0.85228862,-1.17307464) -- (0.00000000,-1.17307464) -- (0.85228862,-1.17307464) -- (1.37903195,0.44807464) -- cycle;
\draw[figboundary] (-0.85228862,-1.17307464) -- (0.00000000,-1.17307464) -- (0.85228862,-1.17307464);
\fill[black!85] (0.00000000,1.45000000) circle (1.6pt);
\fill[black!85] (-1.37903195,0.44807464) circle (1.6pt);
\fill[black!85] (-0.85228862,-1.17307464) circle (1.6pt);
\fill[black!85] (0.85228862,-1.17307464) circle (1.6pt);
\fill[black!85] (1.37903195,0.44807464) circle (1.6pt);
\fill[figBlue] (0.00000000,-1.17307464) circle (2.7pt);
\node[below=4pt,text=figBlue] at (0,-1.17307500) {$w$, degree $2$};
\draw[figBlue,dashed,line width=0.7pt] (-0.85228862,-1.17307500) -- (-1.40,-1.50);
\draw[figBlue,dashed,line width=0.7pt] (0.85228862,-1.17307500) -- (1.40,-1.50);
\node at (0,0) {face: six edges};
\end{scope}
\draw[figarrow] (5.2,1.9) -- (8.4,1.9);
\node[align=center,text=figBlue] at (6.8,2.65) {insert one vertex\\on an outer-boundary edge};
\node at (3.0,-0.2) {cap: $(h,6)$-patch, boundary length $b$};
\node at (10.9,-0.2) {new patch: $(h+1,5)$, boundary length $b+1$};
\node[text=figGrey] at (7.0,-0.95) {one vertex and one edge added; the number of bounded faces is unchanged};
\end{tikzpicture}%
\caption{The edge subdivision used in Proposition~\ref{prop:finite-caps}.
Only the chosen face and the continuation of the outer boundary are
shown; the rest of the cap is suppressed. The blue edge lies on the
outer boundary. Subdivision replaces it by two edges and inserts a
vertex $w$ of degree two. The chosen face now has six graph edges,
including the two collinear edges at $w$. For a cap with $h$ hexagons
and six pentagons, the resulting patch has $h+1$ hexagons and five
pentagons, while its boundary length increases from $b$ to $b+1$.}
\label{fig:boundary-subdivision}
\end{figure}
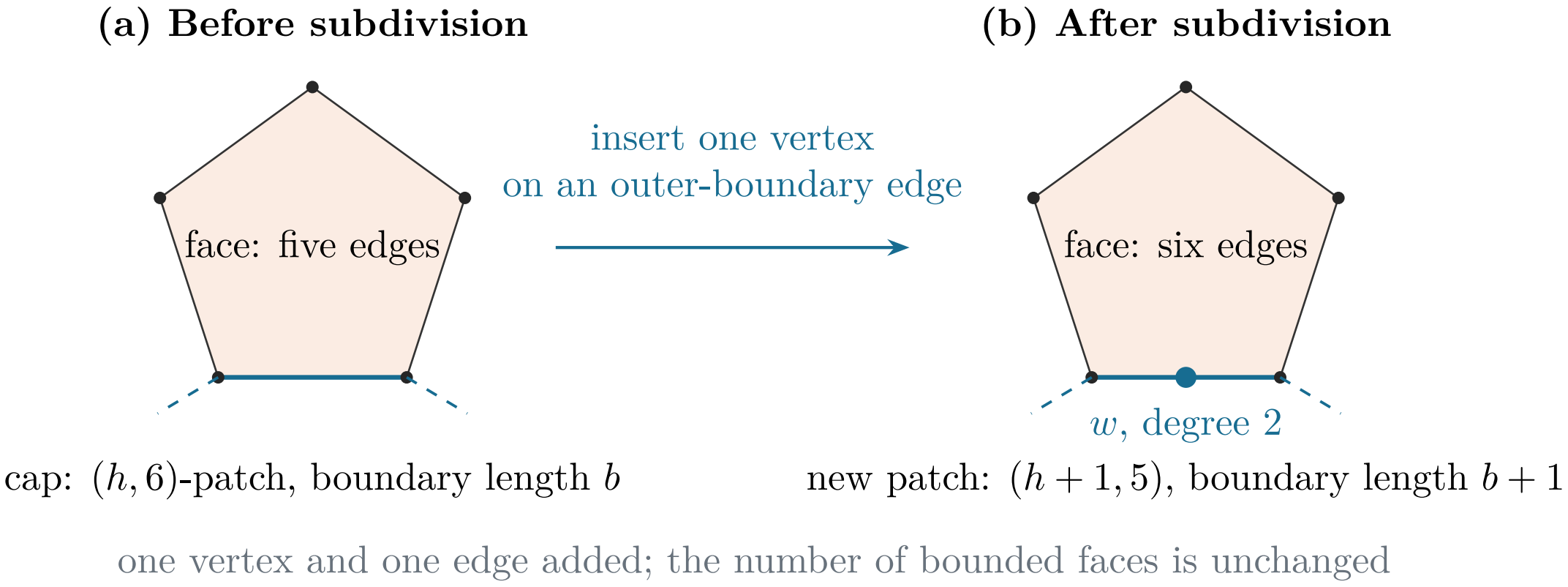

The local operation in this proof is shown in
Figure~\ref{fig:boundary-subdivision}, where $w$ denotes the inserted
degree-two vertex. The operation increases the number of hexagons by
one while preserving the total number of bounded faces.

\begin{proposition}[Disjoint nice caps in sufficiently long nanotubes]
\label{prop:disjoint-caps}
For every fixed tube type $(\ell,m)$ there is an integer
$N_{\ell,m}<\infty$ such that every capped nanotube $F$ of that type
with $|V(F)|\ge N_{\ell,m}$ admits two vertex-disjoint nice caps
$C_-$ and $C_+$ of the same type. The closed region between their
boundary cycles is a finite standard $(\ell,m)$-tube segment.
\end{proposition}

\begin{proof}
For the simultaneous normalization assertion we apply Andova, Blenku\v{s}, Do\v{s}li\'{c},
Kardo\v{s} and \v{S}krekovski (2015) \cite[Theorem~2.1, p.~533]{Andova2015Diameter}, using the nice-cap
convention in Definition~\ref{def:nice-cap}. This fixed-type theorem,
based on the cap normalization of \cite{Brinkmann2002} and recalled in
\cite[Section~2.1.3, p.~359]{Andova2016}, states that when the vertex
number is sufficiently large relative to the fixed parameters, both
caps can be chosen nice and disjoint. The discussion following
Theorem~2.4 in the latter reference explains that the two nice-cap
conventions differ by the insertion of fewer than $\ell+m$ hexagons.
For fixed $(\ell,m)$, this bounded adjustment can be absorbed into the
threshold, which therefore depends only on $(\ell,m)$.

We explain the compatibility of that normalization with our cutting
convention. A cap in Definition~\ref{def:nanotube}, continued by the
corresponding infinite end, is a half-tube of the same type. Beyond any
fixed cutting cycle, this end contains translated standard cycles with
boundary pattern $(23)^\ell(32)^m$ on the cap side. Moving the cut to
such a cycle changes only finitely many hexagons and not the half-tube
or its translation vector. Thus arbitrary initial cutting cycles give
the same notion of tube type as in the quoted normalization. We use
the simultaneous conclusion for the original finite fullerene; separate
normalizations of two auxiliary half-tubes alone would not establish
disjointness inside $F$.

It remains to justify the assertion about the new middle region, which
does not follow merely from the original choice of cuts. The disjoint
nice caps contain all twelve pentagons. Their complement is therefore
an annulus tiled entirely by hexagons. Its two boundary patterns are
complementary to those of the corresponding nice caps. Attach an
infinite standard tube end at each boundary, using the cycle
identifications supplied by the standard boundary patterns. At a
boundary vertex with degree $d$ in the cap, the annular side has degree
$5-d$, and the attached end has degree $d$. The degree after gluing is
$(5-d)+d-2=3$.

Recall that a \emph{covering projection} is a map for which every
sufficiently small neighbourhood of a base point has disjoint
homeomorphic copies as its inverse image. Its \emph{universal cover}
is a connected, simply connected covering space, where simply
connected means that every loop is null-homotopic.
A \emph{deck transformation} is a homeomorphism of the covering space
that leaves the projection unchanged; these transformations form the
deck group under composition. A \emph{lift} is a point, path or cell
above a specified point, path or cell of the base space.
The \emph{fundamental group} consists of loops based at a point,
identified when they are homotopic with that base point fixed, and
its group operation is concatenation of loops.

Give every hexagon the metric of a regular Euclidean hexagon of side
length one. The resulting surface is an orientable complete flat
cylinder: it consists of a finite middle annulus and two standard
infinite ends. Its universal cover is a complete simply connected flat
surface, hence isometric to $\R^2$. The lifted cellulation is the
regular hexagonal tiling. A generator of the deck group acts freely as
an orientation-preserving Euclidean isometry, so it is a nonzero
translation. An essential loop in either attached end generates the
fundamental group of the whole cylinder, and its translation is
$\tau_{\ell,m}$ up to a symmetry of the tiling. The completed cylinder
therefore has type $(\ell,m)$, and its middle annulus is the required
standard tube segment.
\end{proof}

\begin{lemma}[Linear count of tube segments modulo translation]
\label{lem:tube-segments}
Fix $(\ell,m)$ and $b\in\N$, and let
$C_{\ell,m}=\HH/\langle\tau_{\ell,m}\rangle$. Put
\[
 \mathsf G^{\mathrm{tr}}_{\ell,m}
 =\Lambda/\langle\tau_{\ell,m}\rangle.
\]
The superscript $\mathrm{tr}$ denotes residual lattice translations.
For $n\in\N$, let $\mathscr A_{\ell,m,b}(n)$ be the collection of
compact annular subcomplexes of $C_{\ell,m}$ with at most $n$ vertices
and with both boundary components essential simple cycles of length
$b$, together with an ordering of the two boundary components and,
on each component, a chosen starting vertex and orientation. Here an
orientation is a direction in which to traverse that boundary cycle.
The quotient group $\mathsf G^{\mathrm{tr}}_{\ell,m}$ is the group of
lattice translations remaining on the cylinder; it acts by translating
an annulus and both its boundary markings together. The notation
$\mathscr A_{\ell,m,b}(n)/\mathsf G^{\mathrm{tr}}_{\ell,m}$ denotes the
set of orbits of marked annuli under this action, so two marked annuli
represent the same orbit exactly when one is a translate of the other.
There is a finite counting constant $K_{\ell,m,b}$, depending only on
$(\ell,m,b)$, such that, for all $n\ge1$,
\[
 \#\bigl(\mathscr A_{\ell,m,b}(n)/
              \mathsf G^{\mathrm{tr}}_{\ell,m}\bigr)
 \le K_{\ell,m,b}(n+1).
\]
Consequently, the same upper bound applies to the number of marked
isomorphism classes of these tube segments, and to any subclass with
prescribed boundary patterns.
\end{lemma}

\begin{proof}
The residual translation group $\mathsf G^{\mathrm{tr}}_{\ell,m}$
acts cocompactly on the cylinder, meaning that translates of a compact
region cover the cylinder; in this cellulation there are consequently
only finitely many cell orbits. It is a finitely generated abelian
group of rank one. Thus
\[
 \mathsf G^{\mathrm{tr}}_{\ell,m}\cong\Z\oplus K
\]
for a finite abelian group $K$. This direct sum consists of pairs with
an integer coordinate and a coordinate in $K$, with componentwise
group operations.

Choose representatives $v^{(0)}_1,\ldots,v^{(0)}_t$ for the finitely
many vertex orbits, where $t\in\N$ is their number. The translation
action is free, so every vertex $v$ has a unique expression
\[
 v=\gamma_{\mathrm{tr}}(v)\cdot v^{(0)}_{\iota(v)},\
 \iota(v)\in\{1,\ldots,t\},\
 \gamma_{\mathrm{tr}}(v)\in\mathsf G^{\mathrm{tr}}_{\ell,m}.
\]
Here $\iota(v)$ is its vertex-orbit index, $\gamma_{\mathrm{tr}}(v)$ is its translation
label, and the dot denotes the translation action. The group is
written additively. Adjacency changes the label by an element of a
finite symmetric set, since there are finitely many edge orbits.
Fix a finite symmetric generating set $S^{\mathrm{tr}}_{\ell,m}$
containing these changes; symmetric means that the additive inverse
of every generator is also included. This choice is kept fixed for
the given tube type. For $g\in\mathsf G^{\mathrm{tr}}_{\ell,m}$, define
its \emph{word length} $|g|_{\mathrm{tr}}$ to be the minimum number of
generators from $S^{\mathrm{tr}}_{\ell,m}$ whose sum is $g$, with length
zero for the identity. A word-metric ball of integer radius $R\ge0$
is the set of elements with $|g|_{\mathrm{tr}}\le R$, and its
cardinality is $O_{\ell,m}(R+1)$. A path of length $L$ changes its
translation label by an element of word length at most $L$.

There are only finitely many
$\mathsf G^{\mathrm{tr}}_{\ell,m}$-orbits of essential simple $b$-cycles:
move a vertex of such a cycle to one of the finitely many vertex-orbit
representatives and use local finiteness. Choose one cycle
representative from each orbit and denote the resulting finite list
by $\Gamma_1,\ldots,\Gamma_s$, where $s$ is the number of cycle orbits.

Choose a translation orbit of marked annuli and translate a
representative so that its first boundary is some $\Gamma_i$.
Its second boundary has the form $a\Gamma_j$ for some
$a\in\mathsf G^{\mathrm{tr}}_{\ell,m}$, where $a\Gamma_j$ is the image
of $\Gamma_j$ under that residual translation. Since the annulus is
connected and has at most $n$ vertices, a vertex on its first boundary
can be joined inside it to one on its second boundary by a path of
length at most $n-1$. The translation labels $\gamma_{\mathrm{tr}}(v)$ of vertices in the
finitely many $\Gamma_i$ lie in a fixed finite set, so
\[
 |a|_{\mathrm{tr}}\le n+O_{\ell,m,b}(1).
\]
There are only $O_{\ell,m,b}(n+1)$ possibilities for $a$.
Two disjoint essential cycles in a cylinder determine a unique compact
annular region between them. Counting the pairs $(\Gamma_i,a\Gamma_j)$
therefore bounds the number of normalized annuli. Each boundary admits
$2b$ markings, giving at most $(2b)^2$ choices in total.
Finally, translation-equivalent marked annuli are isomorphic; passing
from translation orbits to marked isomorphism classes can only decrease
the count.
\end{proof}

\begin{proposition}[Polynomial lower bound for fullerenes]
\label{prop:enumeration}
There are a positive lower-bound constant $c_0$ and a finite size
threshold $N_0$ such that
\begin{equation}\label{eq:enumeration}
 |\cF_N|\ge c_0N^9
\end{equation}
for every $N\in\cN$ with $N\ge N_0$.
\end{proposition}

\begin{proof}
Write $N=2n$. In the notation of Engel and Smillie (2025) \cite[Definition~1.5 and Theorem~3.26]{EngelSmillie2025}, $\mathrm{BB}_n$ is the
unweighted (``naive'') number of oriented fullerenes with $2n$ vertices.
``Oriented'' means that an orientation of the sphere is included and
isomorphisms preserve it; ``unweighted'' means that each such
isomorphism class contributes one, regardless of its automorphisms.
Let $q$ be the formal generating-series variable. The weight-$10$
Eisenstein series in their normalization is
\[
 E_{10}(q)=-\frac1{264}+\sum_{n\ge1}\sigma_9(n)q^n,
 \ \sigma_9(n)=\sum_{d\mid n}d^9,
\]
where the divisor sum is over the positive divisors $d$ of $n$.
The subscript $10$ is its modular weight. Their explicit generating
series has a unique weight-$10$ term
\[
 c_*E_{10}(q),\ c_*=\frac{809}{2^{15}3^{13}5^2}>0.
\]
All other nonconstant terms are Eisenstein series, including the
weight-$2$ quasimodular series, of weight at most $9$, possibly with
$q$ replaced by $q^d$ for fixed positive integers $d$.
In their normalization, the coefficient of $q^n$ in $E_{10}$ is
$\sigma_9(n)=\sum_{d\mid n}d^9$. The divisor-sum formula for the
remaining coefficients gives, for every fixed $\varepsilon>0$,
\begin{equation}\label{eq:BB}
 \mathrm{BB}_n=c_*\sigma_9(n)+O_\varepsilon(n^{8+\varepsilon}).
\end{equation}
Fixed substitutions $q\mapsto q^d$ satisfy the same estimate on their
supported coefficients.

Take $\varepsilon=1/2$. Since $\sigma_9(n)\ge n^9$, for all sufficiently
large $n$ and a fixed positive error-bound constant $C$,
\[
 \mathrm{BB}_n\ge c_*n^9-Cn^{17/2}\ge\frac{c_*}{2}n^9.
\]
By the spherical embedding uniqueness noted in Section~\ref{sec:intro},
one unoriented fullerene graph isomorphism class
determines at most two oriented spherical map classes. It determines
only one if an orientation-reversing automorphism identifies the two
orientations. Consequently
\[
 \mathrm{BB}_n\le 2|\cF_{2n}|,\
 |\cF_{2n}|\ge\frac{c_*}{4}n^9.
\]
Absorbing $2^{-9}$ into the constant proves \eqref{eq:enumeration}.
\end{proof}

\section{\bf Local defects and bounded-circumference nanotubes}
\label{sec:geometry}

For a fullerene $F$ with a specified root $o\in V(F)$, put
\[
 P(F)=\{v\in V(F):v\text{ is incident with a pentagonal face}\}.
\]
Equation~\eqref{eq:pentagons} gives $|P(F)|\le60$.
Let $T_F=F^*$ be the dual triangulation of the sphere, with each dual
vertex drawn in the corresponding primal face. Let $S^2$ denote the
underlying topological sphere, and put
\[
 Q_F=\{x\in V(T_F):\deg_{T_F}(x)=5\},\ S_F=S^2\setminus Q_F.
\]
Thus $P(F)$ is a set of primal vertices, $Q_F$ is a set of dual
vertices, and $S_F$ is the surface obtained by removing those dual
vertices. The primal graph $F$ lies in $S_F$. This is a sphere with twelve distinct
punctures regardless of pentagon adjacency. We may choose the primal
embedding to join the barycentres of adjacent dual triangles through
their common edge; this does not change its embedded graph type.

We now specify the metric and covering notation. Give each triangular
face of $T_F$ the metric of an equilateral Euclidean triangle of side
length one, and glue along common edges by length-preserving maps.
The resulting \emph{piecewise Euclidean} path metric on the whole
cone surface $S^2$ is denoted by $d_{\mathrm{PE}}$, where ``PE''
abbreviates piecewise Euclidean. Path distance is the infimum of the
lengths of curves joining two points. On $S_F$, the intrinsic path
metric uses only curves avoiding $Q_F$; on a cover it uses the lengths
of their projected curves. These surface distances differ from the
edge-counting graph distance $d_F$.
For a metric space $X$ with distance $d_X$, a point $x\in X$ and a real
radius $R\ge0$, we use
\[
 B_X(x,R)=\{y\in X:d_X(x,y)<R\},\
 \overline B_X(x,R)=\{y\in X:d_X(x,y)\le R\}.
\]
Thus metric balls are open unless a bar is present; the earlier graph
ball $B_G(o,r)$ is instead an induced graph using distance at most
$r$. In particular, $B_{\mathrm{PE}}$ refers to the metric
$d_{\mathrm{PE}}$ on the entire base surface, including its cone points.

A \emph{geodesic} is a shortest path, parametrized by its length; a
geodesic space has such a path between every pair of points. A
$\CAT(0)$ space is a geodesic metric space in which the distance
between points on the sides of a geodesic triangle is at most the
distance between the corresponding points in its Euclidean comparison
triangle, whose side lengths are the same. The $\CAT(1)$ condition
uses comparison triangles in the unit sphere and applies to triangles
of perimeter less than $2\pi$. The word ``locally'' means that the
condition holds in sufficiently small neighbourhoods, with their
metrics induced from the ambient space. A \emph{length space} has distance equal to the
infimum of path lengths; it is \emph{complete} if every Cauchy sequence
converges in it.
A vertex's \emph{link} records the directions of incident triangles,
with angular distance; its total length is the cone angle. An
\emph{infinite-angle cone} has angular coordinate in $\R$, rather than
in a circle, and includes an apex at radial distance zero. The closed
\emph{star} of a vertex is the union of its incident closed triangles;
the open star consists of the relative interiors of all cells
containing that vertex.

\begin{lemma}[CAT(0) completion of the punctured dual]
\label{lem:completion}
With the piecewise Euclidean metric just specified, let
\[
 \pi:\wtS\longrightarrow S_F
\]
be the universal covering projection, and equip its covering space
$\wtS$ with the lifted path metric. Denote its metric completion by
$\hatS$: this is the space obtained by adding the limits of Cauchy
sequences, identifying two sequences when their mutual distances tend
to zero. We identify $\wtS$ with its dense isometric image in $\hatS$;
$d_{\wtS}$ and $d_{\hatS}$ denote the lifted metric and its completed
extension, respectively. Then $\hatS$ is a complete $\CAT(0)$ length space.
The added points are infinite-angle cone points over $Q_F$. They form
a uniformly discrete set, meaning that distinct pairs have a common
positive lower bound on their distance.
Every point of $\wtS$ has a Euclidean neighbourhood;
the link at an added point is the infinite line obtained by unwrapping
the length-$5\pi/3$ link at a degree-five vertex.
\end{lemma}

\begin{proof}
The total angle at a degree-six vertex is $2\pi$, and at a degree-five
vertex it is $5\pi/3$. Thus $S_F$ is flat. Choose $\varepsilon>0$ so
small that the balls of radius $\varepsilon$ around the twelve points
of $Q_F$ are disjoint and lie in the corresponding open vertex stars.
For $q\in Q_F$, set
\[
 U_q=B_{\mathrm{PE}}(q,\varepsilon)\setminus\{q\}.
\]
For a path-connected space $X$, write $\pi_1(X)$ for its fundamental
group, suppressing the choice of base point when it is immaterial.
The notation $\pi_1(X)=0$ means that this group is trivial.
The inclusion $\pi_1(U_q)\to\pi_1(S_F)$ is injective, since a nonzero
power of a peripheral loop (a loop going once around the puncture $q$)
is nontrivial in the fundamental group of a
twelve-punctured sphere. Each component of $\pi^{-1}(U_q)$ is therefore
the universal cover of a punctured Euclidean cone. Its angular
coordinate is unwrapped, and filling its missing apex gives an
infinite-angle cone neighbourhood. Paths between distinct such apices
must leave one lifted $\varepsilon$-neighbourhood and enter another,
so their distance in the completion is at least $2\varepsilon$.

We classify Cauchy sequences to show that these are all the added
points. Projection is $1$-Lipschitz, meaning that it does not increase
distance, so for a Cauchy sequence
$(x_n)\subset\wtS$, the points $\pi(x_n)$ converge to some $z$ in the
compact base cone surface $S^2$.
If $z\notin Q_F$, choose an evenly covered Euclidean ball about $z$
whose closure avoids $Q_F$, and a smaller concentric ball. Eventually
the projected sequence lies in the smaller ball. Two lifts in different
components of the larger ball can only be joined by a path projecting
outside that ball, with a fixed positive lower bound on its length.
The Cauchy property therefore puts the tail in one component, where it
converges to the lift of $z$.

If $z=q\in Q_F$, eventually $\pi(x_n)\in B_{\mathrm{PE}}(q,\varepsilon/4)
\setminus\{q\}$. Points in different components of $\pi^{-1}(U_q)$
with such projections can only be joined by a path leaving $U_q$; its
length is at least $3\varepsilon/2$. Hence the tail lies in a single
component of $\pi^{-1}(U_q)$. Its radial distance to $q$ tends to zero,
which is precisely convergence to that component's added apex. This
also distinguishes sequences converging to ordinary points within a
punctured neighbourhood from those converging to its apex. There are no
other completion points.

The projection extends uniquely to a $1$-Lipschitz map
\[
 \bar\pi:\hatS\longrightarrow S^2,
\]
mapping each new apex to its associated point of $Q_F$.
Small neighbourhoods of ordinary points are Euclidean. To check the
metric near an added apex $\xi$, fix $0<\eta_0<\varepsilon/4$ in its
completed lifted cone neighbourhood. A path joining two points of
radial distance less than $\eta_0$ and leaving the lifted
$\varepsilon$-neighbourhood has length at least
$2(\varepsilon-\eta_0)>2\eta_0$, whereas their cone distance is at most
$2\eta_0$. Hence the ambient completion metric on this smaller
neighbourhood agrees with the infinite-angle Euclidean cone metric;
see \cite[Chapter~I.5, Definition~5.6]{BridsonHaefliger1999} for the
metric cone construction. Its link is a metric line and is $\CAT(1)$,
so the Euclidean cone criterion
\cite[Theorem~II.3.14]{BridsonHaefliger1999}
makes this neighbourhood $\CAT(0)$. Thus $\hatS$ is locally $\CAT(0)$.

To establish simple connectedness after completion, fix
$0<\eta<\varepsilon/2$ and, for each added apex $\xi$, choose its open
cone neighbourhood $V_\xi=B_{\hatS}(\xi,\eta)$. These neighbourhoods
are pairwise disjoint. Both
$V_\xi$ and
\[
 V_\xi\cap\wtS=V_\xi\setminus\{\xi\}
 \cong (0,\eta)\times\R
\]
are contractible. The image of any loop in $\hatS$ is compact and meets
only finitely many added points, say $\xi_1,\ldots,\xi_t$, because
they are uniformly separated. The loop lies in
\[
 Y=\wtS\cup V_{\xi_1}\cup\cdots\cup V_{\xi_t}.
\]
The original universal cover is open in the completion and is simply
connected. Applying van Kampen successively to this open cover gives
$\pi_1(Y)=0$. Every loop in $\hatS$ is therefore null-homotopic.
The completion of a length space is a length space, and $\hatS$ is
complete by construction. Since it is connected, simply connected
and locally $\CAT(0)$, the Cartan--Hadamard theorem implies that
$\hatS$ is $\CAT(0)$
\cite[Theorem~II.4.1(2)]{BridsonHaefliger1999}.
\end{proof}

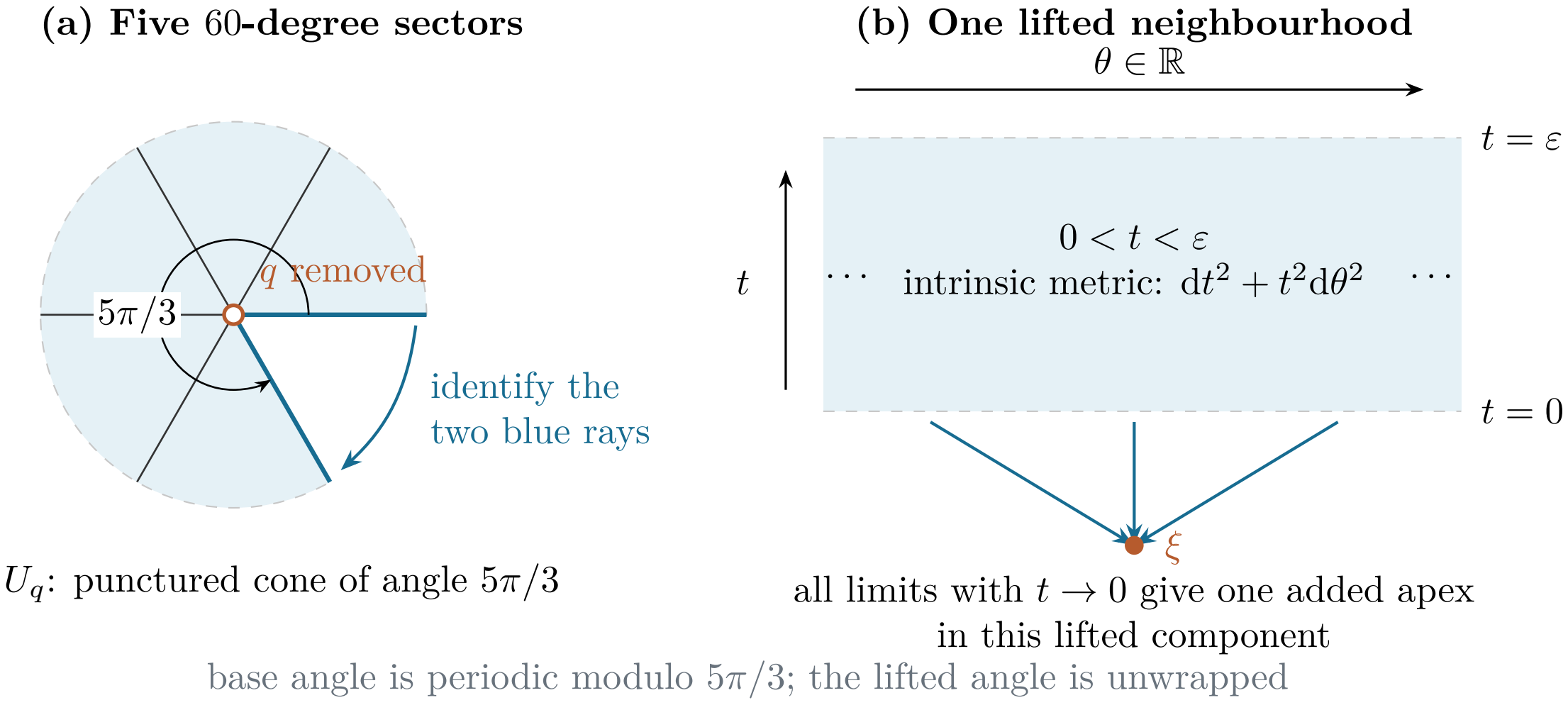
\begin{figure}[htbp]
\centering
\begin{tikzpicture}[figtext,x=1cm,y=1cm]
\node[fighead] at (2.65,4.85) {(a) Five $60$-degree sectors};
\node[fighead] at (10.6,4.85) {(b) One lifted neighbourhood};
\begin{scope}[shift={(2.2,2.15)}]
  \foreach \a in {0,60,120,180,240} {
    \pgfmathsetmacro{\b}{\a+60}
    \path[fill=figPaleBlue] (0,0) -- (\a:1.8)
      arc[start angle=\a,end angle=\b,radius=1.8] -- cycle;
    \draw[figedge] (0,0) -- (\a:1.8);
  }
  \draw[figghost] (0:1.8) arc[start angle=0,end angle=300,radius=1.8];
  \draw[figboundary] (0,0) -- (0:1.8);
  \draw[figboundary] (0,0) -- (300:1.8);
  \draw[-{Stealth[length=1.5mm]},line width=0.5pt] (0:0.7) arc[start angle=0,end angle=300,radius=0.7];
  \node[fill=white,inner sep=1pt] at (-0.9,0) {$5\pi/3$};
  \draw[figOrange,fill=white,line width=1pt] (0,0) circle (2.5pt);
  \node[above right=3pt,text=figOrange] at (0,0) {$q$ removed};
  \draw[figarrow] (1.7,-0.10) to[bend left=20] (1.00,-1.45);
  \node[align=left,text=figBlue,anchor=west] at (1.7,-0.9) {identify the\\two blue rays};
\end{scope}
\node at (2.65,-0.35) {$U_q$: punctured cone of angle $5\pi/3$};
\path[fill=figPaleBlue] (7.7,1.25) rectangle (13.65,3.8);
\draw[figghost] (7.7,1.25) -- (13.65,1.25);
\draw[figghost] (7.7,3.8) -- (13.65,3.8);
\node[anchor=west] at (13.7,3.8) {$t=\varepsilon$};
\node[anchor=west] at (13.7,1.25) {$t=0$};
\node at (7.95,2.5) {$\cdots$};
\node at (13.4,2.5) {$\cdots$};
\draw[-{Stealth[length=1.7mm]},line width=0.6pt] (7.35,1.45) -- (7.35,3.5);
\node[anchor=east] at (7.15,2.45) {$t$};
\draw[-{Stealth[length=1.7mm]},line width=0.6pt] (8.0,4.25) -- (13.3,4.25);
\node[above] at (10.65,4.25) {$\theta\in\mathbb R$};
\node[align=center] at (10.6,2.65) {$0<t<\varepsilon$\\intrinsic metric: ${\rm d}t^2+t^2{\rm d}\theta^2$};
\foreach \x in {8.7,10.6,12.5} {
  \draw[figarrow] (\x,1.15) -- (10.6,0.0);
}
\fill[figOrange] (10.6,0.0) circle (2.5pt);
\node[anchor=west,text=figOrange] at (10.75,-0.02) {$\xi$};
\node[align=center] at (10.6,-0.65) {all limits with $t\to0$ give one added apex\\in this lifted component};
\node[text=figGrey] at (7.0,-1.25) {base angle is periodic modulo $5\pi/3$; the lifted angle is unwrapped};
\end{tikzpicture}%
\caption{The punctured cone and one component of its lifted
neighbourhood in Lemma~\ref{lem:completion}. Five Euclidean sectors,
each of angle $\pi/3$ and radial range $0<t<\varepsilon$, have total
angle $5\pi/3$. Identifying the blue rays gives the punctured cone
$U_q$; the hollow orange marker indicates that just the point $q$
is deleted. The outer circular arc is excluded. The right panel is
an angular coordinate chart for one component of $\pi^{-1}(U_q)$.
The base angular coordinate is periodic modulo $5\pi/3$, while the
lifted angle ranges over $\R$. Every sequence in this component with
$t\to0$ converges in the completion to the same added apex $\xi$,
regardless of its angles. The arrows indicate this completion
identification. Each lifted punctured component contributes its own
apex.}
\label{fig:cone-cover}
\end{figure}

Figure~\ref{fig:cone-cover} describes the local covering and completion
in this lemma. Its coordinates are the radial distance
$t\in(0,\varepsilon)$ from the missing cone point and the unwrapped
angle $\theta\in\R$. The displayed coordinate strip carries the
intrinsic metric ${\rm d}t^2+t^2{\rm d}\theta^2$.

\Needspace{10\baselineskip}
\begin{lemma}[Hexagonal development]\label{lem:development}
For every $r\in\N_0,$ there is $a_r\in\mathbb{N}$ such that the following
holds. If $F$ is a fullerene with a vertex $o\in V(F)$ satisfying
$d_F(o,P(F))>a_r$, let $\wtF=\pi^{-1}(F)$ be its full lifted graph,
consisting of all lifted vertices and edges, and let $\widetilde o$ be
a lifted vertex with $\pi(\widetilde o)=o$. Here $a_r$ is a separation
threshold from the pentagon-incident vertex set, and distances and
balls in $\wtF$ use its graph metric.
Then
\[
 B_{\wtF}(\widetilde o,r+1)\cong B_{\HH}(\rho,r+1)
\]
as rooted induced graphs.
\end{lemma}

\begin{proof}
For $v\in V(F)$, let $\tau_v$ be the corresponding triangular face of
$T_F$, and let $z_v$ be its barycentre (the average of its three vertex
positions in Euclidean coordinates). Edge adjacency of dual triangles
is adjacency of primal vertices, and
\[
 v\in P(F)\ \Longleftrightarrow\
 \tau_v\text{ is incident with a point of }Q_F.
\]
There is an absolute metric-comparison constant $C_0$, independent of
$F$, such that, for every real radius $R\ge0$,
\begin{equation}\label{eq:metric-comparison}
 d_{\mathrm{PE}}(z_v,q)\le R,\ q\in Q_F
 \ \Longrightarrow\
 d_F(v,P(F))\le C_0(R+1).
\end{equation}
Here $d_{\mathrm{PE}}$ is the metric on the base cone surface.
To see this, subdivide a minimizing geodesic from $z_v$ to $q$ into at
most $10R+1$ pieces of length at most $\delta=1/10$.
A ball of radius $\delta$ meets at most six triangles. Indeed, if its
centre is within $2\delta$ of a vertex $x$, it is contained in
$B_{\mathrm{PE}}(x,3\delta)$, which lies in the star of $x$ because
$3\delta$ is smaller than the altitude of a unit equilateral triangle.
That star has at most six triangles. Otherwise the ball cannot meet two
incident edges: in a $60^\circ$ sector, a point within distance
$\delta$ of both sides is within $2\delta$ of the vertex. It also
cannot cross two nonincident edges at this scale, and hence meets at
most two triangles.
Triangles met consecutively by a piece of the geodesic share an edge
or a vertex. In the latter case, they can be joined through that
vertex's star by a chain of at most six edge-adjacent triangles.
Concatenating these chains proves \eqref{eq:metric-comparison}, for
example with $C_0=360$.

Let $\wtz$ be the barycentre in the lifted triangle corresponding to
$\widetilde o$, so $\pi(\wtz)=z_o$. If an added apex were at distance
at most $R$ from
$\wtz$ in $\hatS$, its image under $\bar\pi$ would be a point $q\in Q_F$
with $d_{\mathrm{PE}}(z_o,q)\le R$. Equation~\eqref{eq:metric-comparison}
would then give $d_F(o,P(F))\le C_0(R+1)$.
Set
\[
 R_r=r+4,\ a_r=C_0(R_r+1).
\]
The constant $R_r$ is the auxiliary surface radius used for
development, while $a_r$ is the graph-distance threshold in the lemma.
The closed ball $\overline B_{\hatS}(\wtz,R_r)$ contains no added point.
The distance between barycentres of edge-adjacent unit equilateral
triangles is $\sqrt3/3<1$, and every point of such a triangle is at
distance less than $1$ from its barycentre. All lifted triangles at
face-adjacency distance at most $r+1$ from the central triangle thus
lie in $\overline B_{\hatS}(\wtz,R_r-1)$.

The open ball
\[
 U_r=B_{\hatS}(\wtz,R_r)
\]
is convex in the $\CAT(0)$ space $\hatS$, simply connected, and locally
Euclidean. Continuing an initial identification of one oriented
triangle with a triangle of the standard triangular tiling gives a
developing map $\dev:U_r\to\R^2$, that is, the local isometry obtained
by successively unfolding adjacent triangles into the Euclidean plane.
It is injective: the geodesic segment
between any two points of $U_r$ stays in $U_r$, and develops to a
straight segment of the same length. Equal developed endpoints
therefore force the original points to coincide.

Each lifted triangle at face-adjacency distance at most $r$ has all
three edge-neighbours in $U_r$. Induction on face-adjacency distance
now identifies the lifted radius-$(r+1)$ face neighbourhood with the
corresponding neighbourhood in the triangular tiling. Injectivity of
development also preserves and reflects adjacency between triangles
in that collection. Its face-adjacency graph is $\HH$, proving the
assertion for induced graph balls.
\end{proof}

\begin{lemma}[Short essential cycle]\label{lem:short-cycle}
Fix $r\in\N_0$ and put $L_r=2(r+1)$, the cycle-length bound associated
with this observation radius. If
\[
 d_F(o,P(F))>a_r,\ B_F(o,r)\not\cong B_{\HH}(\rho,r),
\]
then there is a simple cycle $C$ in $F$, not null-homotopic in $S_F$,
such that
\begin{equation}\label{eq:short-cycle}
 |C|\le L_r,\
 \max_{v\in V(C)}d_F(o,v)\le r+1.
\end{equation}
\end{lemma}

\begin{proof}
If projection were injective on $B_{\wtF}(\widetilde o,r+1)$, path
lifting and Lemma~\ref{lem:development} would identify $B_F(o,r)$ with
$B_{\HH}(\rho,r)$. The extra layer ensures that all edges between
vertices of the radius-$r$ ball are also accounted for. Hence there
are distinct vertices
\[
 \widetilde x,\widetilde y\in B_{\wtF}(\widetilde o,r+1),
 \ \pi(\widetilde x)=\pi(\widetilde y).
\]
Join them by a walk through $\widetilde o$ of length at most $2(r+1)$.
Its projection is a closed walk $W$ whose lift has distinct endpoints;
therefore $W$ is not null-homotopic in $S_F$.

Splitting a closed walk at a repeated vertex expresses its homotopy
class, after a change of base point where needed, as a product of
conjugates of the classes of two shorter closed walks. If both shorter
walks were null-homotopic, so would be the original one. Repeating
this splitting produces a non-null-homotopic simple cycle $C$ using
edges and vertices of $W$. Immediate edge backtracks are
null-homotopic and can be discarded. Thus $|C|\le2(r+1)$, and every
vertex of $C$ lies within distance $r+1$ of $o$.
\end{proof}

A simple cycle in the spherical embedding separates the sphere into
two closed discs. Choose one of these discs and keep the choice fixed;
denote it by $D_C$. Define $p(C)=|Q_F\cap D_C|$, the number of punctures
in that disc, equivalently the number of pentagonal faces on the
chosen side. The other side has $12-p(C)$ pentagons. The quantity
$\min\{p(C),12-p(C)\}$ is independent of which side was chosen.

\begin{lemma}[The six--six split]\label{lem:six-six}
For every $r\in\N_0,$ there is $D_r\in\mathbb{N}$ such that
\[
 d_F(o,P(F))>D_r,\ B_F(o,r)\not\cong B_{\HH}(\rho,r)
\]
imply that the cycle in Lemma~\ref{lem:short-cycle} has exactly six
pentagons on each side.
\end{lemma}

\begin{proof}
Non-null-homotopy in the punctured sphere implies that neither side is
free of punctures. Hence $1\le p(C)\le11$. Suppose
$q=\min\{p(C),12-p(C)\}\le5$.
The subgraph in the closed disc on that side is a patch with boundary
$C$. Indeed, if it had a cut vertex $x$, the connected set $C-x$ could
meet at most one component after deletion of $x$; here $C-x$ is the
cycle with $x$ and its incident cycle edges removed, and is a connected
path (or the unchanged cycle if $x$ is not on it). Any other component
would lie strictly inside the disc and would have no connection to
the rest of $F$ except through $x$, contradicting $3$-connectivity.

The boundary length is at most $L_r$. By
Proposition~\ref{prop:finite-patches}, applied with $\beta=L_r$, there
are only finitely many such patches for $q\in\{1,\ldots,5\}$. Let $K_r(q)$ bound the distance
within any such patch from each boundary vertex to a vertex incident
with a pentagon; take $K_r(q)=0$ if no such patch exists. Put
$K_r=\max_{1\le q\le5}K_r(q)$.
Equation~\eqref{eq:short-cycle} yields
\[
 d_F(o,P(F))\le r+1+K_r.
\]
Choosing an integer $D_r>\max\{a_r,r+1+K_r\}$ rules this out. Thus
$q=6$, which is the required split.
\end{proof}

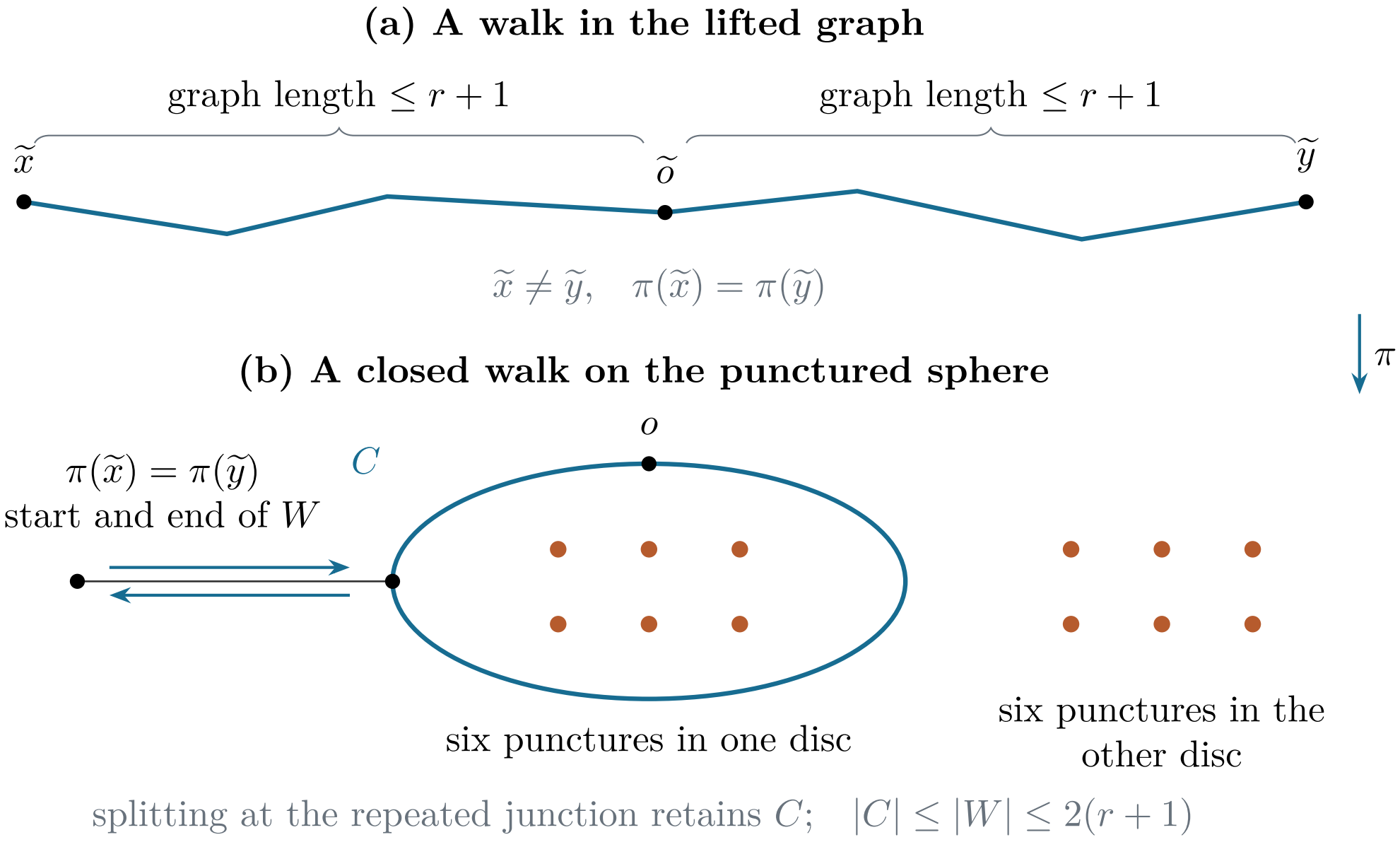
\begin{figure}[htbp]
\centering
\begin{tikzpicture}[figtext,x=1cm,y=1cm]
\node[fighead] at (7.0,6.15) {(a) A walk in the lifted graph};
\draw[figboundary] (1.2,4.5) -- (3.1,4.2) -- (4.6,4.55) -- (7.2,4.4)
  -- (9.0,4.6) -- (11.1,4.15) -- (13.2,4.5);
\foreach \x/\y in {1.2/4.5,7.2/4.4,13.2/4.5} {
  \fill (\x,\y) circle (2pt);
}
\node[above=4pt] at (1.2,4.5) {$\widetilde x$};
\node[above=4pt] at (7.2,4.4) {$\widetilde o$};
\node[above=4pt] at (13.2,4.5) {$\widetilde y$};
\draw[decorate,decoration={brace,amplitude=4pt},draw=figGrey] (1.3,5.05) -- (7.0,5.05);
\node[above=4pt] at (4.15,5.05) {graph length $\le r+1$};
\draw[decorate,decoration={brace,amplitude=4pt},draw=figGrey] (7.4,5.05) -- (13.1,5.05);
\node[above=4pt] at (10.25,5.05) {graph length $\le r+1$};
\node[text=figGrey] at (7.15,3.7) {$\widetilde x\ne\widetilde y$,\quad $\pi(\widetilde x)=\pi(\widetilde y)$};
\draw[figarrow] (13.7,3.45) -- (13.7,2.7);
\node[right] at (13.7,3.05) {$\pi$};
\node[fighead] at (7.0,2.9) {(b) A closed walk on the punctured sphere};
\draw[figedge] (1.7,0.95) -- (4.65,0.95);
\draw[figboundary] (7.05,0.95) ellipse (2.4 and 1.1);
\fill (1.7,0.95) circle (2pt);
\fill (4.65,0.95) circle (2pt);
\fill (7.05,2.05) circle (2pt);
\node[above=4pt] at (7.05,2.05) {$o$};
\draw[figarrow] (2.0,1.08) -- (4.25,1.08);
\draw[figarrow] (4.25,0.82) -- (2.0,0.82);
\node[align=center] at (2.5,1.8) {$\pi(\widetilde x)=\pi(\widetilde y)$\\start and end of $W$};
\node[text=figBlue] at (4.4,2.08) {$C$};
\foreach \x in {6.2,7.05,7.9} {
  \foreach \y in {0.55,1.25} {\fill[figOrange] (\x,\y) circle (2.2pt);}
}
\foreach \x in {11.0,11.85,12.7} {
  \foreach \y in {0.55,1.25} {\fill[figOrange] (\x,\y) circle (2.2pt);}
}
\node at (7.05,-0.55) {six punctures in one disc};
\node[align=center] at (11.85,-0.45) {six punctures in the\\other disc};
\node[text=figGrey,align=center] at (7.0,-1.25)
  {splitting at the repeated junction retains $C$;\quad $|C|\le |W|\le 2(r+1)$};
\end{tikzpicture}%
\caption{From failure of injectivity to a short essential cycle.
Two distinct lifted vertices have the same projection and are joined
through $\widetilde o$ by a walk of length at most $2(r+1)$. Its
projection is a closed walk $W$. The lower panel displays the case
where $W$ traverses a stem, goes around $C$, and returns along the
stem. Splitting at the repeated junction isolates the simple cycle
$C$ and does not increase length. The junction has three incident
selected edges. The lower panel is a topological chart of the sphere;
the orange dots mark its twelve punctures. The displayed six--six
split applies under the stronger distance hypothesis of
Lemma~\ref{lem:six-six}. Other graph edges are suppressed.}
\label{fig:short-cycle}
\end{figure}

Figure~\ref{fig:short-cycle} illustrates the projection mechanism in
Lemma~\ref{lem:short-cycle} and the subsequent conclusion of
Lemma~\ref{lem:six-six}. We write $|W|$ for the length of a walk $W$,
counting every traversed edge with its multiplicity. The arcs in the
figure represent selected edge paths; their drawn lengths carry no
graph-distance information.

\begin{lemma}[Equality layers are annuli]\label{lem:equality-annulus}
Let $P$ be a six-pentagon patch with at least one internal face and
only hexagons on its boundary. If $b(P^-)=b(P)$, let $R_{\partial}$
be the union of its closed boundary hexagons, including their edges
and vertices. Then $R_{\partial}$ is homeomorphic to
$S^1\times[0,1]$. One boundary component is $\partial P$, and the
other is a single simple cycle. The patch-set $P^-$ has exactly one
member, $P_{\mathrm{rem}}$, bounded by this second cycle.
\end{lemma}

\begin{proof}
By Proposition~\ref{prop:peeling}, the boundary-hexagon adjacency graph
is a simple cycle, each adjacency corresponds to one common edge, and
each face has connected intersection with $\partial P$.
Two nonadjacent bounded faces cannot meet only at a vertex: at a cubic
vertex, any pair of incident bounded faces shares an incident edge.
If three boundary hexagons met at a vertex, they would be pairwise
adjacent. The adjacency cycle would therefore have length three.
The union of those three hexagons would be an embedded closed disc.
All edges of $\partial P$ would lie on the boundary of that disc, so
its boundary would be $\partial P$. The Jordan--Schoenflies theorem
would force this disc to fill $P$, contrary to the existence of an
internal face.

Thus the boundary hexagons are a cyclic family of closed discs meeting
only along the single edges shared by consecutive faces, with no
triple intersections. If there are $h_b$ faces, their union has Euler
characteristic $h_b-h_b=0$. It is a connected orientable compact
subsurface of the sphere and has genus zero. It therefore has exactly
two boundary components. One is $\partial P$; the other is a simple
cycle bounding the inner complementary disc. The remaining faces fill
this disc and form one patch. In particular, there is no splitting of
the remainder in an equality step.
\end{proof}

In the inner-dual terminology introduced in Section~\ref{sec:inputs},
the face-distance from a patch boundary is the distance to the set of
its boundary faces, which have distance zero.

\begin{lemma}[Deep six-pentagon patches contain a tube annulus]
\label{lem:deep-patch}
For every integer $L\ge 1,$ there is an integer depth threshold $s(L)$
with the following
property. Let $P$ be a six-pentagon patch with $b(P)\le L$. If every
pentagon has inner-dual face-distance greater than $s(L)$ from the
boundary, then $P$ contains two disjoint nested simple cycles:
$C_{\mathrm{out}}$ is the outer cycle and $C_{\mathrm{in}}$ is the
inner cycle. Their intervening closed region, with its vertices,
edges and hexagonal faces, is isomorphic as a cellulated annulus to a
finite annular subcomplex of a standard hexagonal cylinder. Here the
isomorphism preserves vertices, edges, faces and their incidences.
Only finitely many tube parameters can occur, with the finite set
depending solely on $L$.
\end{lemma}

\begin{proof}
Starting with $\cP_0=\{P\}$, at each stage $j\in\N_0$ delete all
boundary hexagons in each component of $\cP_j$, and denote the
resulting patch-set by $\cP_{j+1}$. We stop
when a pentagon reaches a boundary. Before stopping the total pentagon
number is six. Write
\[
 b_j=b(\cP_j),\ k_j=|\cP_j|.
\]
Thus $j\in\N_0$ is the peeling-stage index, $b_j$ is the total
boundary length and $k_j$ is the number of surviving components.
For each stage $j$, index the components as
$\cP_j=\{P_{j,1},\ldots,P_{j,k_j}\}$ and let $p_{j,i}$ be the
number of pentagons in $P_{j,i}$. Before stopping,
$\sum_{i=1}^{k_j}p_{j,i}=6$. If every component has an internal face,
Proposition~\ref{prop:peeling} gives
\begin{equation}\label{eq:patchset-peeling}
 b_{j+1}\le b_j-2\sum_{i=1}^{k_j}(6-p_{j,i})
          =b_j-12(k_j-1).
\end{equation}
If a component has no internal face, it consists entirely of boundary
hexagons and disappears at the next step. Its positive boundary length
is lost, while every other component has nonincreasing boundary length
by the same proposition. Thus $b_{j+1}\le b_j$ always, and equality can
occur only when $k_j=1$ and the unique component contains all six
pentagons. In that case Lemma~\ref{lem:equality-annulus} shows that the
deleted layer is an annulus and that the remainder is again one
six-pentagon patch. Call such a transition an \emph{equality step}.

We record why the original face-distance controls this procedure. A
face exposed after a deletion shares an edge with a face just removed:
an edge on its new outer boundary was previously incident with a
deleted face, unless it was already an outer-boundary edge. Removing
edges belonging to no surviving face creates no additional shortcut
in the inner dual. Inductively, every boundary face of $\cP_j$ had
distance at most $j$ from the original boundary. Thus, for any integer
$s\ge0$, a pentagon at original distance greater than $s$ cannot reach
a boundary by stage $s$.

There are at most $L$ strict decreases while the patch-set is nonempty,
since the boundary sum is a positive integer initially at most $L$.
Set
\[
 J_L=L+(L+1)2^L+1,\ s(L)=J_L+1.
\]
Here $J_L$ is the transition budget used to locate a repeated boundary
state, and $s(L)$ is the depth threshold in the lemma.
Under the stated distance hypothesis, the first $J_L$ transitions occur
before a pentagon is exposed. At least $(L+1)2^L+1$ are equality
steps, divided into at most $L+1$ runs by the strict steps. One run
therefore has at least $2^L+1$ consecutive equality steps.

During this equality run the patch-set has a unique component;
denote that component at stage $j$ by $P_j=P_{j,1}$.
Let $a$ be the starting
stage of the chosen run and $q$ its number of transitions. Write the
corresponding nested patches as
\[
 P_a\supset P_{a+1}\supset\cdots\supset P_{a+q},
\  q\ge2^L+1.
\]
Their boundary lengths are all some $b\le L$. These boundary cycles
are pairwise disjoint and nested. Indeed, at a boundary vertex of a
patch every incident bounded face is a boundary face; all such faces
are deleted in the next transition. Hence
\[
 V(P_{j+1})\cap V(\partial P_j)=\varnothing.
\]
Each remainder is a disc by Lemma~\ref{lem:equality-annulus}, so
disjointness and nesting persist throughout the run.

Orient each boundary with the patch to its left. Choose an arbitrary
starting vertex and list the boundary vertices in this orientation as
$v_{j,0},\ldots,v_{j,b-1}$. The set $\{2,3\}^b$ consists of
length-$b$ words with entries $2$ or $3$. For a word $w$ in this set,
let $[w]_{\mathrm{cyc}}$ denote its equivalence class under cyclic
rotation, with the orientation retained. Define the linear
representative word and the boundary state by
\[
 w_j=(\deg_{P_j}(v_{j,0}),\ldots,\deg_{P_j}(v_{j,b-1}))
       \in\{2,3\}^{b},\
 \sigma_j=[w_j]_{\mathrm{cyc}}.
\]
The state $\sigma_j$ is independent of the chosen starting vertex.
There are at most $2^b\le2^L$ such states, so
$\sigma_u=\sigma_v$ for some stage indices $a\le u<v\le a+q$ in the
run; this equality means equality of their cyclic-word classes.
The region
$A$ between $C_{\mathrm{out}}=\partial P_u$ and
$C_{\mathrm{in}}=\partial P_v$ is an all-hexagon annulus. Equality of
states supplies an orientation-compatible cycle isomorphism
\[
 \varphi:C_{\mathrm{in}}\longrightarrow C_{\mathrm{out}}
\]
matching degrees in the respective inner patches: for each vertex
$x\in V(C_{\mathrm{in}})$,
$\deg_{P_v}(x)=\deg_{P_u}(\varphi(x))$. Thus $\varphi$ specifies the
boundary identification used in the gluing below.

Copies of $A$ can be glued end-to-end by $\varphi$. At a boundary
vertex whose degree in the inner patch is $d\in\{2,3\}$, the degree
on the annular side is $5-d$: the two cycle edges are shared, and the
third edge lies on exactly one side. At each vertex on a seam, the total degree is
therefore
\[
 (5-d)+d-2=3.
\]
The boundary orientations give an orientable surface homeomorphic to
$S^1\times\R$, tiled by hexagons with three faces at every vertex.
After assigning regular unit Euclidean hexagons, it is locally flat
and complete. Completeness follows because a finite annular block with
disjoint compact boundaries repeats in both directions, with a
positive distance between consecutive seams.

Its universal cover is a complete simply connected flat surface and
hence isometric to $\R^2$, with the regular hexagonal tiling as its
lifted cellulation. A generator of the deck group is a free
orientation-preserving Euclidean symmetry of this tiling. It is neither
the identity nor a rotation, since a nontrivial rotation has a fixed
point. It must therefore be a nonzero lattice translation. Our annulus
$A$ is a subannulus of the resulting standard cylinder.

Finally, a lift of either boundary cycle is an edge path of length
$b$ joining a point to its translate. The translation vector has
Euclidean norm at most $b\le L$. A lattice has only finitely many
vectors of bounded norm, proving the finite-type assertion.
\end{proof}

\begin{figure}[htbp]
\centering
\begin{tikzpicture}[figtext,x=1cm,y=1cm]
\node[fighead] at (3.15,5.2) {(a) Repeated boundary state};
\node[fighead] at (10.85,5.2) {(b) Repeat the annular block};
\path[fill=figPaleBlue] (3.1,2.5) circle (1.9);
\path[fill=figPaleGrey] (3.1,2.5) circle (1.0);
\draw[figboundary] (3.1,2.5) circle (1.9);
\draw[figboundary] (3.1,2.5) circle (1.0);
\draw[figarrow] (3.1,4.4) arc[start angle=90,end angle=130,radius=1.9];
\draw[figarrow] (3.1,3.5) arc[start angle=90,end angle=145,radius=1.0];
\node[text=figBlue] at (3.1,4.73) {$C_{\mathrm{out}}=\partial P_u$};
\node at (1.1,4.3) {$P_u$};
\node at (3.1,3.15) {$P_v$};
\node[align=center] at (3.1,3.88) {$A$\\all hexagons};
\foreach \x in {2.65,3.1,3.55} {
  \foreach \y in {2.1,2.55} {\fill[figOrange] (\x,\y) circle (2pt);}
}
\fill (4.1,2.5) circle (2pt);
\fill (5.0,2.5) circle (2pt);
\draw[figarrow] (4.2,2.62) -- (4.86,2.62);
\node[above=2pt,text=figBlue] at (4.55,2.62) {$\varphi$};
\node[below=3pt] at (4.1,2.5) {$x$};
\node[anchor=west] at (5.12,2.5) {$\varphi(x)$};
\draw[figGrey,line width=0.45pt] (3.1,1.5) -- (3.1,0.48);
\node at (3.1,0.20) {$C_{\mathrm{in}}=\partial P_v$};
\node[align=center] at (3.1,-0.48) {$\sigma_u=\sigma_v$,\quad $|C_{\mathrm{out}}|=|C_{\mathrm{in}}|=b$};
\path[fill=figPaleBlue] (8.0,1.7) rectangle (13.7,3.7);
\draw[figedge] (8.0,1.7) -- (13.7,1.7);
\draw[figedge] (8.0,3.7) -- (13.7,3.7);
\foreach \x in {8.0,9.9,11.8,13.7} {
  \draw[figBlue,dashed,line width=0.7pt] (\x,3.7) arc[start angle=90,end angle=270,x radius=0.30,y radius=1.0];
  \draw[figboundary] (\x,1.7) arc[start angle=270,end angle=450,x radius=0.30,y radius=1.0];
}
\foreach \x in {8.95,10.85,12.75} {\node at (\x,2.7) {$A$};}
\node at (7.25,2.7) {$\cdots$};
\node at (14.45,2.7) {$\cdots$};
\foreach \x in {9.9,11.8} {
  \draw[figarrow] (\x-0.4,4.08) to[bend left=20] (\x+0.4,4.08);
  \node[above=1pt] at (\x,4.23) {$\varphi$};
}
\node[align=center] at (10.85,1.12)
  {Every vertex on a seam has degree\\$(5-d)+d-2=3$.};
\draw[figedge] (10.30,0.25) -- (10.85,0.25) -- (11.40,0.25);
\draw[figedge] (10.85,0.25) -- (10.85,-0.32);
\fill (10.85,0.25) circle (2pt);
\node[anchor=west,text=figGrey] at (11.7,0.25) {a seam vertex};
\node[text=figGrey,align=center] at (7.1,-1.45)
  {orientation-compatible gluing gives $S^1\times\mathbb R$;\\
   its flat hexagonal cellulation is $\mathbb H/\langle\tau\rangle$ for a nonzero lattice translation $\tau$};
\end{tikzpicture}%
\caption{Repeated states produce a standard tube annulus in
Lemma~\ref{lem:deep-patch}. The annular block $A$ lies between the
nested cycles $\partial P_u$ and $\partial P_v$; its faces are all
hexagons. Orange dots mark interiors of the six pentagonal faces in
$P_v$. The arrows orient each boundary with its respective patch
on the left; the two induced boundary orientations of $A$ are
opposite. Equality $\sigma_u=\sigma_v$ of the oriented cyclic
boundary-state classes yields the degree-matching map
$\varphi:C_{\mathrm{in}}\to C_{\mathrm{out}}$.
For a boundary vertex $x\in V(C_{\mathrm{in}})$, let
$d=\deg_{P_v}(x)=\deg_{P_u}(\varphi(x))\in\{2,3\}$.
Repeating the identification in both directions gives a cylinder
homeomorphic to $S^1\times\R$. At the vertex formed by identifying
$x$ with $\varphi(x)$, the two annular blocks contribute degrees
$5-d$ and $d$. Subtracting the two common boundary edges counted
twice gives $(5-d)+d-2=3$. Thus every vertex on a seam has degree
three. The complete flat hexagonal cylinder is the translation
quotient established in the proof. These are topological drawings
with the individual face boundaries suppressed.}
\label{fig:annulus-gluing}
\end{figure}
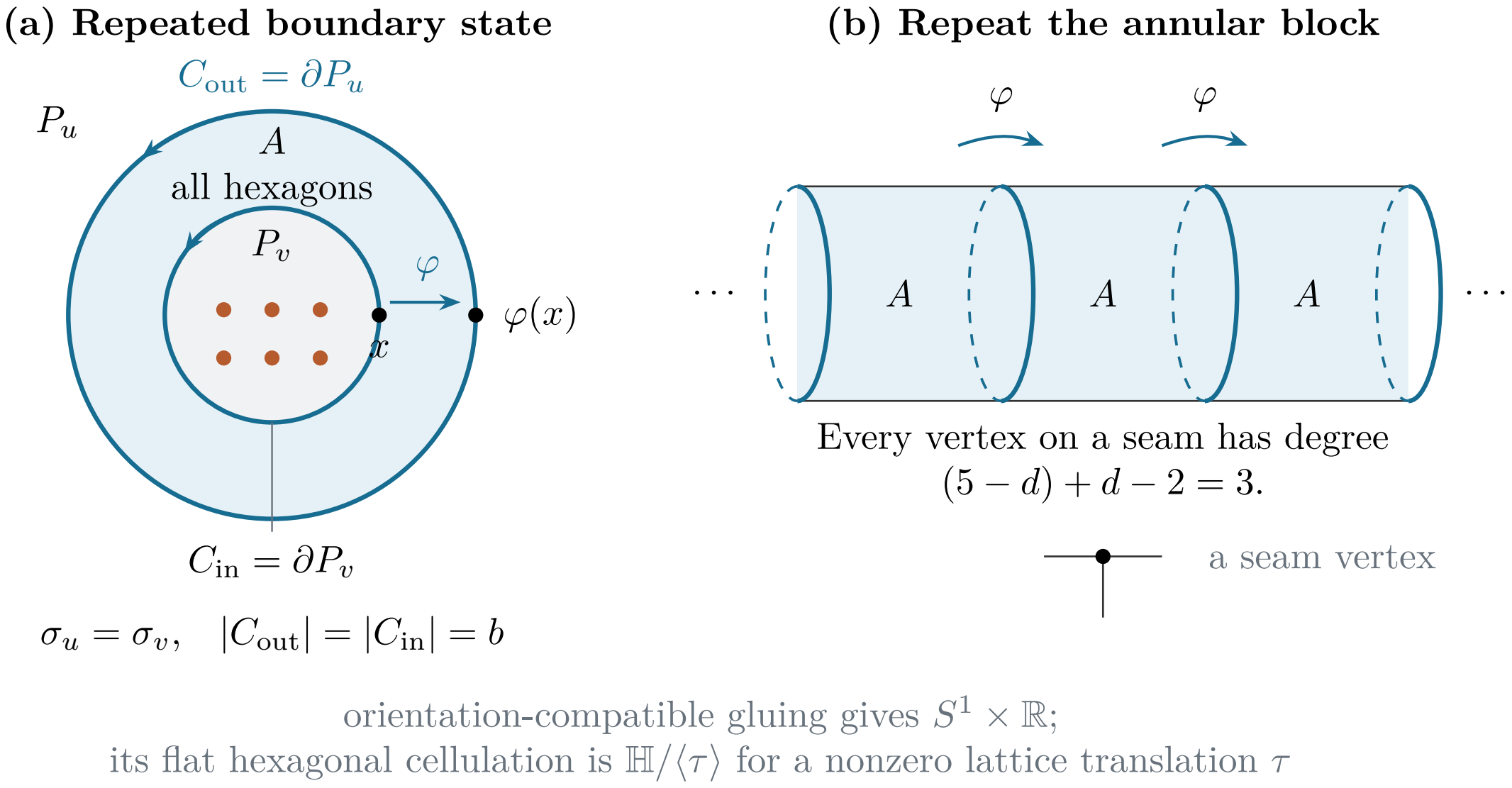

Figure~\ref{fig:annulus-gluing} records the repeated-state step of
this proof. The circular boundaries show their nesting; their
combinatorial lengths are both $b$. The map $\varphi$ matches the
degrees in the two inner patches and determines the gluing of copies
of the annulus.

\begin{proposition}[Local defect implies tube type]\label{prop:tube-type}
For every $r\in\N_0,$ there are $D'_r\in\mathbb{N}$ and a finite
set $\cT_r$ of tube parameters such that
\[
 d_F(o,P(F))>D'_r,\ B_F(o,r)\not\cong B_{\HH}(\rho,r)
\]
imply that $F$ is a capped nanotube of a type in $\cT_r$.
\end{proposition}

\begin{proof}
Choose $D'_r>D_r$. Lemmas~\ref{lem:short-cycle} and~\ref{lem:six-six}
give a cycle $C$ of length at most $L_r$ with six pentagons on each
side and with every cycle vertex at distance at most $r+1$ from $o$.
Both discs bounded by $C$ are patches, by the cut-vertex argument in
Lemma~\ref{lem:six-six}.

If, for an integer $t\ge0$, a pentagon on either side has inner-dual
face-distance at most $t$
from the boundary, a chain of $t+1$ faces from a boundary face to that
pentagon gives a graph path from $C$ to a pentagon vertex of length at
most $3t+3$. This follows by moving along the boundary of each face
between successive shared edges; each face has at most six sides.
Choose, for example, an integer
\[
 D'_r>\max\{D_r,\ r+1+3s(L_r)+3\}.
\]
All pentagons on each side then have face-distance greater than
$s(L_r)$ from $C$. Lemma~\ref{lem:deep-patch} supplies a standard
all-hexagon annulus on either side, of a type in a finite set depending
only on $L_r$.

Choose one of these annuli $A$. Its inner boundary encloses the six
pentagons of that side, and the other six lie in the opposite
complementary disc. Both complementary disc subgraphs are patches by
the same cut-vertex argument. They are compatible caps: along either
boundary of $A$, extend the corresponding standard cylinder
indefinitely away from the cap, using the identification of $A$ with a
standard annulus. All seam degrees remain three. Thus
Definition~\ref{def:nanotube} applies, with a type from the required
finite set $\cT_r$. Nice-cap normalization is not needed at this
structural stage.
\end{proof}

\begin{lemma}[Bounded-circumference tube count]\label{lem:tube-count}
For every finite set $\cT$ of tube parameters, there is $C_{\cT}<\infty$
such that, for every positive integer $N$,
\begin{equation}\label{eq:tube-count}
 \#\{F\in\cF_N:F\text{ is a capped nanotube of a type in }\cT\}
 \le C_{\cT}N.
\end{equation}
Here $\cF_N=\varnothing$ when $N\notin\cN$.
\end{lemma}

\begin{proof}
Fix $(\ell,m)\in\cT$. For $N\ge N_{\ell,m}$,
Proposition~\ref{prop:disjoint-caps} supplies two vertex-disjoint nice
caps with a standard tube segment between them. By
Proposition~\ref{prop:finite-caps}, their ordered pair has only finitely
many possible plane-map isomorphism types. Their boundary length is
the fixed number $b_{\ell,m}$.

The middle segment has at most $N$ vertices. By
Lemma~\ref{lem:tube-segments}, its marked isomorphism type has at most
$O_{\ell,m}(N+1)$ possibilities. For chosen representatives of the caps
and the segment, each boundary cycle admits at most $2b_{\ell,m}$
cycle identifications. The total number of gluing descriptions is
therefore $O_{\ell,m}(N+1)$. Every fullerene of this type has at least
one such description, and duplicate descriptions can only enlarge the
upper bound on graph isomorphism classes.

The finitely many sizes $N<N_{\ell,m}$ can be absorbed into the
constant. Summing over the finite set $\cT$ gives
\eqref{eq:tube-count}.
\end{proof}

\section{\bf Proofs of Theorem \ref{thm:main} and Corollary \ref{cor:moments}}
\label{sec:proof}

For a fullerene $F$ and $r\in\N_0$, define its fraction of vertices
with a non-hexagonal radius-$r$ neighbourhood by
\begin{eqnarray}\label{eq:fraction}
 X_r(F)=\frac1{|V(F)|}
 \#\left\{v\in V(F):\, B_F(v,r)\not\cong B_{\HH}(\rho,r)\right\}.
\end{eqnarray}

\begin{proof}[\bf Proof of Theorem~\ref{thm:main}]
Fix $r\in\N_0$ and take $D'_r$ and $\cT_r$ from
Proposition~\ref{prop:tube-type}. Define the bad-ball event $E_{N,r}$
and the near-pentagon event $A_{N,r}$ by
\[
 E_{N,r}=\left\{B_{F_N}(o_N,r)\not\cong B_{\HH}(\rho,r)\right\},
 \ A_{N,r}=\left\{d_{F_N}(o_N,P(F_N))\le D'_r\right\},
\]
and let $T_{N,r}$ be the event that $F_N$ is a capped nanotube of a type
in $\cT_r$. By Proposition~\ref{prop:tube-type},
\begin{equation*}\label{eq:events}
 E_{N,r}\subseteq A_{N,r}\cup T_{N,r}.
\end{equation*}
Note that for a graph $G=(V(G),E(G))$ of maximum degree three and $D\in\N$,
\[
 |B_G(v,D)|\le 1+3\sum_{j=0}^{D-1}2^j=3\cdot2^D-2,\ v\in V(G).
\]
Since $|P(F_N)|\le 60$, conditionally on any fullerene $F_N$,
\begin{equation*}\label{eq:near-pentagon}
 \Prob(A_{N,r}\mid F_N)
 \le\frac{60\left(3\cdot2^{D'_r}-2\right)}{N}.
\end{equation*}
The bound also holds after averaging over $F_N$.
Set $C_r=C_{\cT_r}$, the counting constant from
Lemma~\ref{lem:tube-count} for the fixed finite type set $\cT_r$.
That lemma and Proposition~\ref{prop:enumeration}
yield, for all sufficiently large feasible $N$,
\begin{equation*}\label{eq:rare-tubes}
 \Prob(T_{N,r})\le\frac{C_rN}{|\cF_N|}
                 \le\frac{C_r}{c_0N^8}.
\end{equation*}
Consequently
\begin{equation}\label{eq:combined}
 \Prob(E_{N,r})
 \le\frac{60\left(3\cdot2^{D'_r}-2\right)}{N}
       +\frac{C_r}{c_0N^8}
 =O_r\left(N^{-1}\right).
\end{equation}

For sharpness, the twelve pentagons have a total of sixty vertex-face
incidences. A cubic vertex is incident with at most three pentagons,
so $|P(F_N)|\ge 20$. For any $v\in P(F_N)$, the induced ball $B_{F_N}(v,2)$
contains all five vertices and edges of a pentagonal face incident
with $v$. It contains an odd cycle, whereas each ball of $\HH$ is
bipartite. Therefore, for $r\ge 2$,
\[
 \Prob(E_{N,r}\mid F_N)\ge\frac{|P(F_N)|}{N}\ge\frac{20}{N}.
\]
This with \eqref{eq:combined} imply $\Prob(E_{N,r})=\Theta_r\left(N^{-1}\right).$
\end{proof}

\begin{proof}[\bf Proof of Corollary \ref{cor:moments}] It suffices to prove \eqref{eq:L1-moments} for $r\in\mathbb{N}$. Recall \eqref{eq:fraction}. For a fullerene $F=(V(F),E(F))$, at any vertex $v$ with a hexagonal $r$-ball, $\mu_r(F,v)=\mu_r(\HH,\rho)$; and since
$$0\le \mu_r(F,v),\,\mu_r(\HH,\rho)\le 3^r,\ \forall\,v\in V(F),$$
with $N=|V(F)|$,
\begin{equation*}
 \left|\frac1N\tr(A_F^r)-\mu_r(\HH,\rho)\right|
 =\left|\frac1N\sum_{v\in V(F)}\left(\mu_r(F,v)-\mu_r(\HH,\rho)\right)\right|
 \le 3^r X_r(F).
\end{equation*}
Therefore, by taking expectations and using the uniform root $o_N$ of $F_N,$
\[
\E\left|\frac1N\tr(A_{F_N}^r)-\mu_r(\HH,\rho)\right|\le 3^r \E X_r(F_N)
  =3^r\Prob\bigl(B_{F_N}(o_N,r)\not\cong B_{\HH}(\rho,r)\bigr)
 =O_r\left(N^{-1}\right).
\]
This proves \eqref{eq:L1-moments}.
\end{proof}

\section{\bf Concluding remarks: problems}
\label{sec:remark}

It is an important issue to study the local (weak) limit of many natural random finite graph (network) sequences, which arise from various settings and have high academic significance; see
Angel and Schramm (2003) \cite{AngelSchramm2003}, Albenque, M\'{e}nard and Schaeffer (2021) \cite{Albenque2021}, Budzinski and Louf (2021-2022) \cite{BT-LB2021,BT-LB2022}, and references therein.

In this paper, we prove that uniform random fullerenes $F_N$ converge locally weakly to the
planar hexagonal lattice $\mathbb{H}$ as $N\to\infty$ through $\cN$. This leaves open questions about fullerene geometry at larger
scales, including diameter growth and the distribution of the
pentagons in a typical cage. Such questions complement the problems
of random generation and spectral descriptions discussed by Bille, Buchstaber and Spodarev (2025)
\cite{BilleOpen2025}. A fixed-radius limit supplies a starting point
for them, but additional estimates are needed when the observation
radius grows with the size of the graph. Here we propose the following natural interesting problems.

\begin{problem}\label{prob-Fullerene-scaling-limit}
As $N\rightarrow\infty$ through $\cN$, what is the typical asymptotic behaviour of the diameter $D_N$ for $F_N$ (does $D_N$ grow in $N$ with the order $N^{\alpha}$ for some $\alpha\in (0,1)$)? is there a unique scaling limit for $\left(F_N,d_{F_N}(\cdot,\cdot)/D_N\right)$ in sense of the Gromov-Hausdorff distance? does $\frac{D_N-\mathbb{E}(D_N)}{\sqrt{{\rm Var}(D_N)}}$ converge weakly to the standard Gaussian distribution?
\end{problem}

\begin{problem}\label{prob-Fullerene-LDP}
Let $\mathscr{G}_{*,M}$ be the set of isomorphism classes of connected rooted locally finite graphs with degrees bounded above by a given natural number $M$. Prove that $\{F_N\}_{N}$ satisfies a large deviation principle with a good rate function on $(\mathscr{G}_{*,3},d_{\mathrm{loc}}(\cdot,\cdot))$ as $N\rightarrow\infty$ through $\cN.$
\end{problem}

\begin{problem}\label{prob-process-limit}
Study some asymptotic behaviours for a stochastic process (such as random walk, percolation, and interacting particle system) on fullerenes $F_N$ as $N\rightarrow\infty$
through $\cN$ by the corresponding stochastic process on planar hexagonal lattice $\HH$.
\end{problem}

For a connected locally finite graph $G=(V(G), E(G)),$ define its sparsity as
$$s_G=\sup\limits_{L\subseteq G}\left\{\frac{\vert E(L)\vert}{\vert V(L)\vert}\right\},$$
where the $\sup$ is taken over all finite connected subgraphs $L=(V(L),E(L))$ of $G.$ Clearly, in the considered situation of fullerenes, $s_{F_N}\rightarrow s_H=3$ in probability as $N\rightarrow \infty$ through $\cN$. The following problem is fundamental:

\begin{problem}\label{prob-sparsity-limit}
Given any sequence $\{(G_n,o_n)\}_{n=1}^{\infty}$ of random rooted graphs such that $(G_n,o_n)$ converges locally weakly to a random rooted graph $(G,o)$ as $n\rightarrow\infty,$ and $\left\{s_{G_n}\right\}_{n=1}^{\infty}$ is tight in $[0,\infty)$ (e.g.,\ $s_{G_n}$ is bounded above uniformly). Does $\left\{s_{G_n}\right\}_{n=1}^{\infty}$ converge in law to $s_G$ as $n\rightarrow\infty?$
\end{problem}

\vskip 2mm
\bibliographystyle{plainnat}

\end{document}